\documentclass[11pt]{article}
\pdfoutput=1
\usepackage[margin=1in]{geometry}
\usepackage{amsmath,amssymb,amsthm,mathtools,mathrsfs}
\usepackage{graphicx}
\usepackage{tikz}
\usepackage{subcaption}
\usepackage{xcolor}
\usepackage{enumitem}
\usepackage{microtype}
\usepackage[colorlinks=true,linkcolor=blue!60!black,citecolor=blue!60!black,urlcolor=blue!60!black]{hyperref}
\usetikzlibrary{calc,arrows.meta,positioning,decorations.pathmorphing}

\newtheorem{theorem}{Theorem}[section]
\newtheorem{lemma}[theorem]{Lemma}
\newtheorem{proposition}[theorem]{Proposition}

\newtheorem{claim}[theorem]{Claim}
\theoremstyle{definition}
\newtheorem{definition}[theorem]{Definition}

\newcommand{\R}{\mathbb{R}}

\newcommand{\eps}{\varepsilon}
\DeclareMathOperator{\conv}{conv}
\DeclareMathOperator{\area}{area}
\DeclareMathOperator{\supp}{supp}
\DeclareMathOperator{\pos}{pos}
\DeclareMathOperator{\intt}{int}

\tikzset{
  partition boundary/.style={draw=blue!70!black,line width=.8pt},
  partition ray/.style={partition boundary,-{Stealth[length=1.8mm,width=1.2mm]}},
  construction line/.style={draw=black!45,line width=.45pt,densely dashed},
  construction arrow/.style={construction line,-{Stealth[length=1.5mm,width=1mm]}},
  construction height/.style={draw=black!65,line width=.5pt,<->,>=Stealth}
}
\newcommand{\wheelfigure}{%
\begin{tikzpicture}[x=1.10cm,y=1.10cm,line cap=round,line join=round,font=\small,
  vertex label/.style={font=\footnotesize,inner sep=.8pt,fill=white},
  region label/.style={inner sep=1pt}]
\path[use as bounding box] (-2.25,-2.16) rectangle (2.25,2.16);
\coordinate (v0) at (1.132529,0.199695);
\coordinate (v1) at (0.173966,1.237835);
\coordinate (v2) at (-1.108837,0.403584);
\coordinate (v3) at (-0.827315,-0.827315);
\coordinate (v4) at (0.610000,-1.056551);
\coordinate (b) at (-0.003931,-0.008550);
\draw[partition boundary] (v0)--(v1)--(v2)--(v3)--(v4)--cycle;
\draw[partition ray] (v0)--(1.837134,0.328808);
\fill[blue!70!black] (v0) circle (1.25pt);
\draw[partition ray] (v1)--(0.284263,2.010594);
\fill[blue!70!black] (v1) circle (1.25pt);
\draw[partition ray] (v2)--(-1.793879,0.659107);
\fill[blue!70!black] (v2) circle (1.25pt);
\draw[partition ray] (v3)--(-1.337813,-1.334949);
\fill[blue!70!black] (v3) circle (1.25pt);
\draw[partition ray] (v4)--(0.990637,-1.706311);
\fill[blue!70!black] (v4) circle (1.25pt);
\node[region label] at (1.200,1.280) {$C_1$};
\node[region label] at (-0.850,1.480) {$C_2$};
\node[region label] at (-1.600,-0.250) {$C_3$};
\node[region label] at (-0.200,-1.650) {$C_4$};
\node[region label] at (1.450,-0.850) {$C_5$};
\node[region label] at (0.030,0.000) {$C_6$};
\node[vertex label] at (1.360,-0.030) {$v_0$};
\node[vertex label] at (0.470,1.300) {$v_1$};
\node[vertex label] at (-1.240,0.770) {$v_2$};
\node[vertex label] at (-1.150,-0.730) {$v_3$};
\node[vertex label] at (0.360,-1.250) {$v_4$};
\end{tikzpicture}}

\newcommand{\diagwheelfigure}{%
\begin{tikzpicture}[x=1.10cm,y=1.10cm,line cap=round,line join=round,font=\small,
  vertex label/.style={font=\footnotesize,inner sep=.8pt,fill=white},
  region label/.style={inner sep=1pt}]
\path[use as bounding box] (-2.25,-2.16) rectangle (2.25,2.16);
\coordinate (v0) at (1.100000,0.280000);
\coordinate (v1) at (-0.180000,1.200000);
\coordinate (v2) at (-1.130000,-0.120000);
\coordinate (v3) at (0.060000,-1.100000);
\coordinate (b) at (-0.037500,0.065000);
\draw[partition boundary] (v0)--(v1)--(v2)--(v3)--cycle (v0)--(v2);
\draw[partition ray] (v0)--(1.839375,0.419750);
\fill[blue!70!black] (v0) circle (1.25pt);
\draw[partition ray] (v1)--(-0.272625,1.937750);
\fill[blue!70!black] (v1) circle (1.25pt);
\draw[partition ray] (v2)--(-1.840125,-0.240250);
\fill[blue!70!black] (v2) circle (1.25pt);
\draw[partition ray] (v3)--(0.123375,-1.857250);
\fill[blue!70!black] (v3) circle (1.25pt);
\node[region label] at (1.180,1.250) {$E_1$};
\node[region label] at (-1.200,0.920) {$E_2$};
\node[region label] at (-1.180,-1.200) {$E_3$};
\node[region label] at (1.220,-0.930) {$E_4$};
\node[region label] at (-0.080,0.490) {$T_1$};
\node[region label] at (0.050,-0.370) {$T_2$};
\node[vertex label] at (1.350,0.050) {$v_0$};
\node[vertex label] at (0.060,1.390) {$v_1$};
\node[vertex label] at (-1.370,0.090) {$v_2$};
\node[vertex label] at (0.330,-1.190) {$v_3$};
\end{tikzpicture}}

\newcommand{\cobwebfigure}{%
\begin{tikzpicture}[x=1.10cm,y=1.10cm,line cap=round,line join=round,font=\small,
  vertex label/.style={font=\footnotesize,inner sep=.8pt,fill=white},
  region label/.style={inner sep=1pt}]
\path[use as bounding box] (-2.25,-2.16) rectangle (2.25,2.16);
\coordinate (w) at (0,0);
\coordinate (v0) at (1.222685,0.259890);
\coordinate (v1) at (0.000000,1.100000);
\coordinate (v2) at (-1.027055,-0.218307);
\coordinate (v3) at (-0.000000,-1.250000);
\draw[partition boundary] (v0)--(v1)--(v2)--(v3)--cycle (v0)--(v2) (v1)--(v3);
\draw[partition ray] (v0)--(1.936732,0.411665);
\fill[blue!70!black] (v0) circle (1.25pt);
\draw[partition ray] (v1)--(0.000000,1.980000);
\fill[blue!70!black] (v1) circle (1.25pt);
\draw[partition ray] (v2)--(-1.936732,-0.411665);
\fill[blue!70!black] (v2) circle (1.25pt);
\draw[partition ray] (v3)--(-0.000000,-1.980000);
\fill[blue!70!black] (v3) circle (1.25pt);
\fill[blue!70!black] (w) circle (1.25pt);
\node[region label] at (0.400,0.450) {$T_0$};
\node[region label] at (-0.270,0.300) {$T_1$};
\node[region label] at (-0.260,-0.560) {$T_2$};
\node[region label] at (0.350,-0.330) {$T_3$};
\node[region label] at (1.150,1.180) {$E_0$};
\node[region label] at (-1.150,0.950) {$E_1$};
\node[region label] at (-1.200,-1.300) {$E_2$};
\node[region label] at (1.200,-1.200) {$E_3$};
\node[vertex label] at (1.450,0.040) {$v_0$};
\node[vertex label] at (0.280,1.380) {$v_1$};
\node[vertex label] at (-1.270,-0.020) {$v_2$};
\node[vertex label] at (0.300,-1.430) {$v_3$};
\node[vertex label,font=\scriptsize] at (-0.160,-0.240) {$w$};
\end{tikzpicture}}

\newcommand{\nestedfigure}{%
\begin{tikzpicture}[x=1.18cm,y=1.18cm,line cap=round,line join=round,font=\small]
\coordinate (a0) at (-1.800000,-1.150000);
\coordinate (a1) at (2.050000,-1.000000);
\coordinate (a2) at (-0.350000,1.800000);
\coordinate (v0) at (0.550000,0.200000);
\coordinate (v1) at (-0.250000,0.650000);
\coordinate (v2) at (-0.670000,-0.350000);
\coordinate (v3) at (0.380000,-0.550000);
\draw[partition ray] (a0)--(-2.506667,-1.563333);
\draw[partition ray] (a1)--(2.883333,-1.353333);
\draw[partition ray] (a2)--(-0.476667,2.566667);
\draw[partition boundary] (v0)--(0.903744,0.337298);
\draw[partition boundary] (v1)--(-0.540549,1.412331);
\draw[partition boundary] (v2)--(-1.648039,-0.840837);
\draw[partition boundary] (v3)--(0.732108,-1.051346);
\draw[partition boundary] (a0)--(a1)--(a2)--cycle;
\draw[partition boundary] (v0)--(v1)--(v2)--(v3)--cycle (v0)--(v2);
\fill[blue!70!black] (a0) circle (1.25pt);
\fill[blue!70!black] (a1) circle (1.25pt);
\fill[blue!70!black] (a2) circle (1.25pt);
\fill[blue!70!black] (v0) circle (1.25pt);
\fill[blue!70!black] (v1) circle (1.25pt);
\fill[blue!70!black] (v2) circle (1.25pt);
\fill[blue!70!black] (v3) circle (1.25pt);
\node[anchor=east,xshift=-5pt,yshift=6pt,inner sep=1pt] at (a0) {$a_0$};
\node[anchor=west,xshift=5pt,yshift=6pt,inner sep=1pt] at (a1) {$a_1$};
\node[anchor=east,xshift=-6pt,yshift=4pt,inner sep=1pt] at (a2) {$a_2$};
\node[inner sep=1pt] at (0.860,-0.030) {$v_0$};
\node[inner sep=1pt] at (0.045,0.940) {$v_1$};
\node[inner sep=1pt] at (-0.965,-0.085) {$v_2$};
\node[inner sep=1pt] at (0.100,-0.840) {$v_3$};
\end{tikzpicture}}

\newcommand{\quadrilateralconstructioncoordinates}{%
\coordinate (p0) at (1,0);
\coordinate (p1) at (70:1);
\coordinate (p2) at (-1,0);
\coordinate (p3) at (265:1);
\coordinate (z1) at ({2/9},0);
\coordinate (z3) at ({-1/18},0);
\coordinate (q0) at (p0);
\coordinate (q1) at ($(z1)!0.3125!(p1)$);
\coordinate (q2) at (p2);
\coordinate (q3) at ($(z3)!0.6875!(p3)$);
\coordinate (m02) at ($(q0)!0.5!(q2)$);
\coordinate (m13) at ($(q1)!0.5!(q3)$);
\coordinate (b) at ($(m02)!0.5!(m13)$);}

\newcommand{\qconstructionfigure}{%
\begin{tikzpicture}[x=2.65cm,y=2.65cm,line cap=round,line join=round,font=\small,
  construction label/.style={fill=white,inner sep=1.2pt}]
\path[use as bounding box] (-1.95,-1.24) rectangle (1.95,1.20);
\quadrilateralconstructioncoordinates
\fill[blue!7] (q0)--(q1)--(q2)--(q3)--cycle;
\draw[construction line] (0,0) circle (1);
\draw[construction line] (p0)--(p1)--(p2)--(p3)--cycle;
\draw[construction arrow] (p1)--(z1);
\draw[construction arrow] (p3)--(z3);
\draw[partition boundary] (q0)--(q1)--(q2)--(q3)--cycle;
\draw[construction line] (p2)--(p0);
\coordinate (H1base) at (1.25,0);
\coordinate (H1top) at (H1base|-p1);
\coordinate (h1base) at (1.65,0);
\coordinate (h1top) at (h1base|-q1);
\draw[construction line] (p0)--(h1base);
\draw[construction line] (p1)--(H1top);
\draw[construction line] (q1)--(h1top);
\draw[construction height] (H1base)--node[right,pos=.68,construction label] {$H_1$} (H1top);
\draw[construction height] (h1base)--node[right,midway,construction label] {$h_1$} (h1top);
\coordinate (H3base) at (-1.25,0);
\coordinate (H3bottom) at (H3base|-p3);
\coordinate (h3base) at (-1.65,0);
\coordinate (h3bottom) at (h3base|-q3);
\draw[construction line] (p2)--(h3base);
\draw[construction line] (p3)--(H3bottom);
\draw[construction line] (q3)--(h3bottom);
\draw[construction height] (H3base)--node[left,pos=.72,construction label] {$H_3$} (H3bottom);
\draw[construction height] (h3base)--node[left,midway,construction label] {$h_3$} (h3bottom);
\foreach \v in {p0,p1,p2,p3,q1,q3,z1,z3,b}{\fill[blue!70!black] (\v) circle (1.25pt);}
\node[construction label,above right,xshift=2pt,yshift=2pt] at (p0) {$p_0=q_0$};
\node[construction label,above right,xshift=2pt,yshift=2pt] at (p1) {$p_1$};
\node[construction label,above left,xshift=-2pt,yshift=2pt] at (p2) {$p_2=q_2$};
\node[construction label,below,yshift=-3pt] at (p3) {$p_3$};
\node[construction label,above left,xshift=-3pt,yshift=3pt] at (q1) {$q_1$};
\node[construction label,below right,xshift=3pt,yshift=-2pt] at (q3) {$q_3$};
\node[construction label,below right,xshift=2pt,yshift=-2pt] at (z1) {$z_1$};
\node[construction label,above left,xshift=-2pt,yshift=2pt] at (z3) {$z_3$};
\node[construction label,below right,xshift=2pt,yshift=-3pt] at (b) {$b$};
\node[text=blue!70!black] at (-.53,-.23) {$Q(x)$};
\node[text=black!60] at (-.62,.66) {$D$};
\end{tikzpicture}}

\newcommand{\pconstructionfigure}{%
\begin{tikzpicture}[x=2.20cm,y=2.20cm,line cap=round,line join=round,font=\small,
  construction label/.style={fill=white,inner sep=1.2pt}]
\path[use as bounding box] (-2.65,-1.65) rectangle (2.65,1.30);
\quadrilateralconstructioncoordinates
\foreach \i in {0,1,2,3}{\coordinate (v\i) at ($(b)!1.6!(q\i)$);}
\fill[blue!7] (v0)--(v1)--(v2)--(v3)--cycle;
\draw[construction line] (0,0) circle (1);
\draw[construction line] (q0)--(q1)--(q2)--(q3)--cycle;
\draw[partition boundary] (v0)--(v1)--(v2)--(v3)--cycle (v0)--(v2);
\foreach \i in {0,1,2,3}{%
  \draw[partition ray] (v\i)--($(b)!2.35!(q\i)$);
  \fill[blue!70!black] (v\i) circle (1.25pt);}
\fill[blue!70!black] (b) circle (1.25pt);
\node[construction label,below right,xshift=3pt,yshift=-3pt] at (v0) {$v_0(x)$};
\node[construction label,above left,xshift=-3pt,yshift=3pt] at (v1) {$v_1(x)$};
\node[construction label,above left,xshift=-3pt,yshift=3pt] at (v2) {$v_2(x)$};
\node[construction label,below left,xshift=-3pt,yshift=-3pt] at (v3) {$v_3(x)$};
\node[construction label,below right,xshift=2pt,yshift=-3pt] at (b) {$b$};
\node[construction label] at (.02,.26) {$T_1(x)$};
\node[construction label] at (-.48,-.35) {$T_2(x)$};
\node at (1.28,.88) {$E_1(x)$};
\node at (-1.23,.88) {$E_2(x)$};
\node at (-1.18,-1.13) {$E_3(x)$};
\node at (1.08,-1.13) {$E_4(x)$};
\node[text=black!60] at (-.65,.66) {$D$};
\end{tikzpicture}}

\title{Disproportionate families of convex partitions in the plane}
\author{%
  Grace McCourt\thanks{Department of Mathematics and Applied Mathematical Sciences,
    University of Rhode Island, Kingston, RI, USA.
    \href{mailto:grace.mccourt@uri.edu}{\texttt{grace.mccourt@uri.edu}}.}
  \and
  Daniel McGinnis\thanks{Discrete Mathematics Group, Institute for Basic Science
    (IBS), Daejeon, South Korea.
    \href{mailto:dmcginnis@ibs.re.kr}{\texttt{dmcginnis@ibs.re.kr}}. Daniel McGinnis's research was supported in part by NSF award no. 2402145 and the Institute for Basic Science (IBS-R029-C1).}
  \and
  Shira Zerbib\thanks{Department of Mathematics, Iowa State University,
    Ames, IA, USA.
    \href{mailto:zerbib@iastate.edu}{\texttt{zerbib@iastate.edu}}.
    Shira Zerbib's research was supported in part by NSF CAREER award
    DMS-2336239, the Simons Foundation Collaboration Grant for Mathematicians
    MP-TSM-00002629, and the Scott Hanna Professorship at Iowa State University.}%
}
\date{}

\begin{document}
\maketitle

\begin{abstract}
 Let $S\subseteq \{\alpha=(\alpha_1,\dots,\alpha_k) \mid \alpha_i> 0, \sum_i\alpha_i=1\}$. We say that a family $\mathcal{F}$ of convex partitions of $\R^d$ into $k$ labeled regions is \emph{$S$-disproportionate} if for every  absolutely continuous probability measure $\mu$ on $\mathbb{R}^d$ with bounded support and for every $\alpha\in S$, there exists a partition $(C_1,\dots,C_k)\in\mathcal F$ such that $\mu(C_i)=\alpha_i$ for all $i$.  In this paper, we introduce new $S$-disproportionate families of partitions in $\R^2$, for infinite sets $S$.

\end{abstract}

\section{Introduction}

Mass partition problems ask whether a measure or several measures can be divided into pieces of prescribed size while satisfying geometric constraints. Classical examples include the ham sandwich theorem~\cite{StoneTukey}, the necklace-splitting theorem of Alon~\cite{AlonNecklace}, the Yao--Yao partition theorem~\cite{YaoYao}, and its further extensions. See the survey of Rold\'an-Pensado and Sober\'on~\cite{RoldanSoberonSurvey} for background and many related questions.

In this paper we discuss  convex mass partitions in the plane. A \emph{convex partition} of $\R^d$ is a finite collection of closed convex sets whose union is $\R^d$ and whose pairwise intersections are contained in their boundaries. 
We call a probability measure $\mu$ on $\R^d$ {\em nice} if $\mu$ is absolutely continuous with respect to Lebesgue measure and has bounded support. Let  $\Delta^{k-1}=\{\alpha=(\alpha_1,\dots,\alpha_k) \mid \alpha_i\ge 0, \sum_i\alpha_i=1\}$ be the standard $(k-1)$-simplex,  and let $\operatorname{int}(\Delta^{k-1})$ denote its relative interior. A vector $\alpha \in \operatorname{int}(\Delta^{k-1})$ will sometimes be referred to as a {\em mass vector}.  

\begin{definition} Let  $\mathcal F$ be a family of (convex)  partitions of $\R^d$ into $k$ labeled regions.
\begin{itemize}
    \item  We say that $\mathcal F$ is \emph{equitable} if every nice measure $\mu$ admits a partition $(C_1,\dots,C_k)\in\mathcal F$ with $\mu(C_i)=1/k$ for all $i$.
    \item More generally, for a set $ 
    S\subseteq \operatorname{int}(\Delta^{k-1})$ we say that $\mathcal F$ is 
    $S$-\emph{disproportionate} if for every nice measure $\mu$ and every $\alpha\in S$, there exists a partition $(C_1,\dots,C_k)\in\mathcal F$ such that $\mu(C_i)=\alpha_i$ for all $i$.  Note that      equitable families are $\{(1/k,\dots,1/k)\}$-disproportionate.  
    \item We say that  
    $\mathcal F$ is \emph{fully disproportionate} if it is $S$-disproportionate for $S=\operatorname{int}(\Delta^{k-1})$.
\end{itemize}
\end{definition}

\begin{figure}[t]
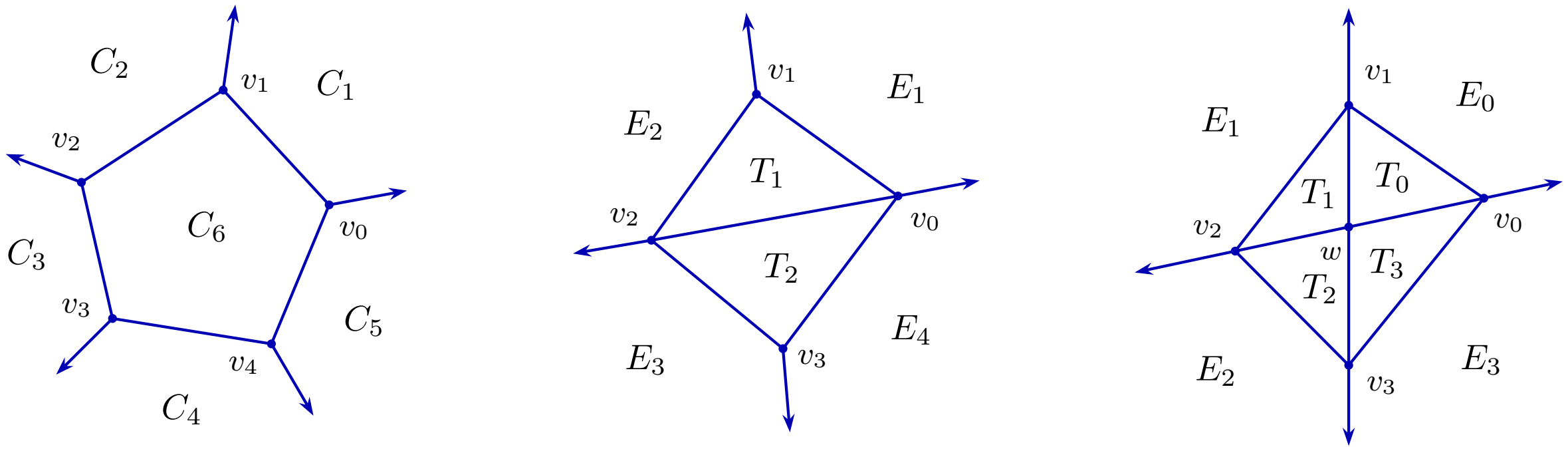

\centering
\begin{subfigure}{0.31\textwidth}
\centering
\wheelfigure
\caption{A 5-wheel.}\label{fig:wheel}
\end{subfigure}\hfill
\begin{subfigure}{0.31\textwidth}
\centering
\diagwheelfigure
\caption{A diagonally dissected 4-wheel.}\label{fig:dissected}
\end{subfigure}\hfill
\begin{subfigure}{0.31\textwidth}
\centering
    \cobwebfigure
\caption{A cobweb.}\label{fig:cobweb}
\end{subfigure}
\caption{Three  families of convex partitions. }
\label{fig:intro-families}
\end{figure}

Several classical families of convex partitions are known to be equitable.
In the plane, two perpendicular lines can divide a nice probability measure
into four equal parts (see \cite{Schulman}). Buck and Buck~\cite{BuckBuck}
proved that three concurrent lines can divide a planar convex body into
six equal-area parts. Ceder~\cite[Theorem~3]{Ceder} extended this result
to measures and, more generally, proved that the six region measures can
be prescribed in the cyclic pattern $a,b,c,a,b,c$, where $a,b,c>0$ and
$a+b+c=1/2$. Thus this family is $S$-disproportionate for this restricted set of vectors.
Schulman~\cite{Schulman} proved equitability of the eight-region cobweb
family (see Figure~\ref{fig:cobweb}), which we further prove in this paper to be $S$-disproportionate for some infinite set $S$.

In higher dimensions, the Yao--Yao theorem~\cite{YaoYao} gives an
equipartition into $2^d$ convex regions such that every affine hyperplane
avoids the interior of at least one region.
Bukh, Matou\v{s}ek, and Nivasch~\cite{BukhMatousekNivasch} proved that, for $d\geq2$,
$2d-1$ hyperplanes containing a common $(d-2)$-dimensional affine
subspace can divide a nice measure on
$\R^d$ into $4d-2$ equal parts. For $d=2$, this recovers the six-region
equipartition theorem.  Sober\'on~\cite{SoberonBalanced} proved that any $d$ absolutely
continuous probability measures on $\R^d$ admit a common convex
equipartition into any number of regions.

\begin{figure}
\begin{center}
    \includegraphics[scale=.3]{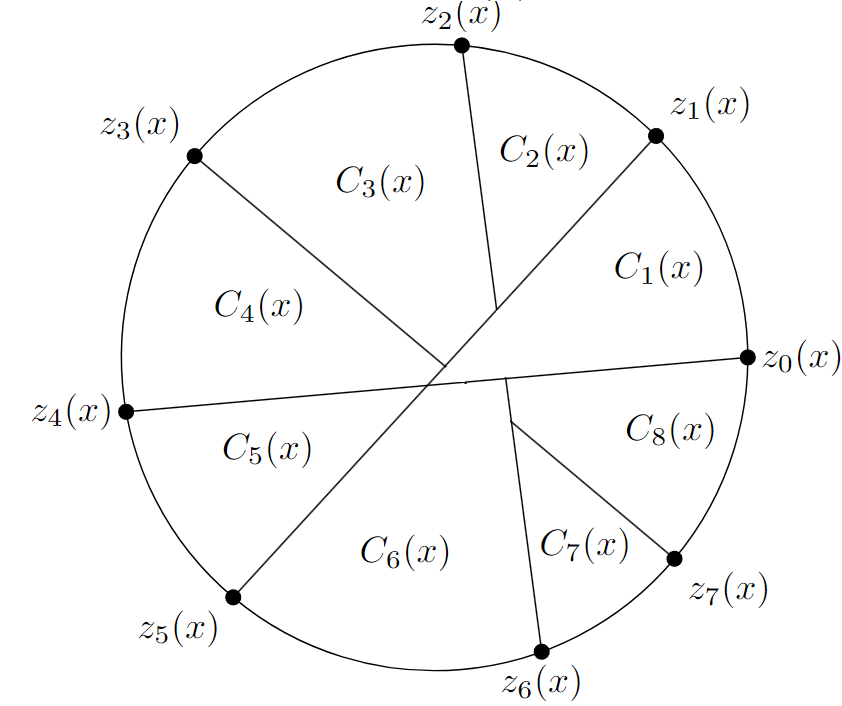}
\end{center}
\caption{A fully disproportionate family of convex partitions induced by interlacing lines, introduced in \cite{UsingKKM}. The  circle is auxiliary.}\label{fig:linepartition}
\end{figure}

Some families are known to satisfy the stronger fully disproportionate property.
Vre\'cica and \v{Z}ivaljevi\'c~\cite[Theorem~2.6]{VrecicaZivaljevic}
proved that extended radial partitions associated with a fixed pointed simplex are fully disproportionate. In the plane, these are 3-wheel partitions, a special case of the more general $n$-wheel partitions studied in this paper. 
Another example was recently given in \cite[Theorem 4.1]{UsingKKM}, where a family of convex partitions induced by interlacing lines  was introduced (see Figure~\ref{fig:linepartition}). 

\medskip

The aim of this paper is to introduce 
 new fully disproportionate  and $S$-disproportionate families of convex partitions in the plane, for certain infinite sets $S$.
Our first result concerns \emph{$n$-wheel partitions}. For an integer $n\ge 3$, an $n$-wheel is obtained from a convex $n$-gon with vertices $v_0,\dots,v_{n-1}$ by extending one ray from each vertex in the direction pointing away from a fixed point $b$ in the interior of the $n$-gon. This produces $n$ unbounded outer regions $C_1,\dots, C_n$ together with the central polygonal region $C_{n+1}$ (see Figure \ref{fig:wheel}). We prove:

\begin{theorem}\label{thm:wheel}
For every integer $n\ge 3$, every nice measure $\mu$ on $\R^2$, and every choice of positive numbers $\alpha_1,\dots,\alpha_{n+1}$ with $\sum_{i=1}^{n+1}\alpha_i=1$, there exists an $n$-wheel whose corresponding regions $C_1,\dots,C_{n+1}$ satisfy
$\mu(C_i)=\alpha_i$ for all $1\le i\le n+1$.
 Thus the family of  $n$-wheels is fully disproportionate.
\end{theorem}

The second family of partitions we discuss is the family of  \emph{diagonally dissected 4-wheel partitions}. It is restricted to partitions with 6 regions. 
A partition in this family is  obtained from a 4-wheel partition with vertices $v_0,v_1,v_2,v_3$  in counterclockwise order, by dissecting the 4-gon into two bounded regions $T_1=\conv\{v_0,v_1,v_2\}$ and  $T_2=\conv\{v_0,v_2,v_3\}$. Thus the partition has 4 unbounded outer regions $E_1,\dots, E_4$ and two bounded regions $T_1,T_2$
(see Figure~\ref{fig:dissected}). 
 We prove: 

\begin{theorem}\label{thm:diagonal-intro}
Let $\mu$ be a nice measure on $\R^2$, and let
$
\alpha_1,\alpha_2,\alpha_3,\alpha_4,\beta_1,\beta_2$ be positive numbers such that 
$
\alpha_1+\alpha_2+\alpha_3+\alpha_4+\beta_1+\beta_2=1.$
Then there exists a diagonally dissected $4$-wheel partition such that the  convex  regions $E_1,E_2,E_3,E_4, T_1 ,T_2$ in this partition satisfy
$
\mu(E_i)=\alpha_i$ for  $1\le i\le 4$, and  $\mu(T_j)=\beta_j$ for $j=1,2$.
In particular, diagonally dissected 4-wheel partitions are fully disproportionate. 
\end{theorem}

The third family we discuss is the family of \emph{cobweb partitions}, which was introduced by Schulman \cite{Schulman}.
A cobweb partition is a convex partition of the plane into 8 regions, four bounded and four unbounded, using two lines, their intersection point $w$, and a quadrilateral whose vertices $v_0,v_1,v_2,v_3$ lie on the four rays determined by the lines. Thus a cobweb partition has 4 bounded regions $T_0=\conv\{v_0,v_1,w\}$, $T_1=\conv\{v_1,v_2,w\}$, $T_2=\conv\{v_2,v_3,w\}$ and $T_3=\conv\{v_3,v_0,w\}$ and 4 outer unbounded regions $E_0,\dots,E_3$ (see Figure \ref{fig:cobweb}). 

Schulman proved in  \cite{Schulman} that the family of cobweb partitions is equitable. We generalize Schulman's result by proving that this family is $S$-disproportionate, for an infinite set $S$. 

\begin{theorem}\label{thm:cobweb-intro}
Let $\mu$ be an absolutely continuous probability measure on $\R^2$ (bounded support is not required). For every $c\in(0,1)$ there exists a cobweb partition such that $
\mu(T_i)=\frac c4$ and $\mu(E_i)=\frac{1-c}{4}$ for all 
$0\le i\le 3$. Thus the family of cobweb partitions is $S$-disproportionate for $$S=\Big\{\Big(\frac{c}{4},\frac{c}{4},\frac{c}{4},\frac{c}{4},\frac{1-c}{4},\frac{1-c}{4},\frac{1-c}{4},\frac{1-c}{4}\Big) : 0<c<1\Big\}.$$ 
\end{theorem}

We further show that the family of cobweb partitions is not fully disproportionate.

Families of fully disproportionate partitions can be used   recursively to obtain many more families of fully disproportionate partitions, by applying the following theorem on  {\em nested partitions}.

\begin{theorem}\label{thm:nesting-intro}
Let $T$ be a finite rooted tree. For each internal vertex $u$, suppose that $u$ has $d(u)$ children and is assigned a fully disproportionate family $\mathcal F_u$ of convex partitions of $\R^2$ into $d(u)$ labeled regions. Then for every nice measure $\mu$ on $\R^2$  and every  mass vector $\alpha$ indexed by the leaves of $T$, there exists a convex partition realizing the masses $\alpha$ and obtained by recursively refining the region corresponding to each internal vertex $u$ with a partition from $\mathcal F_u$.
\end{theorem}

\begin{figure}[t]
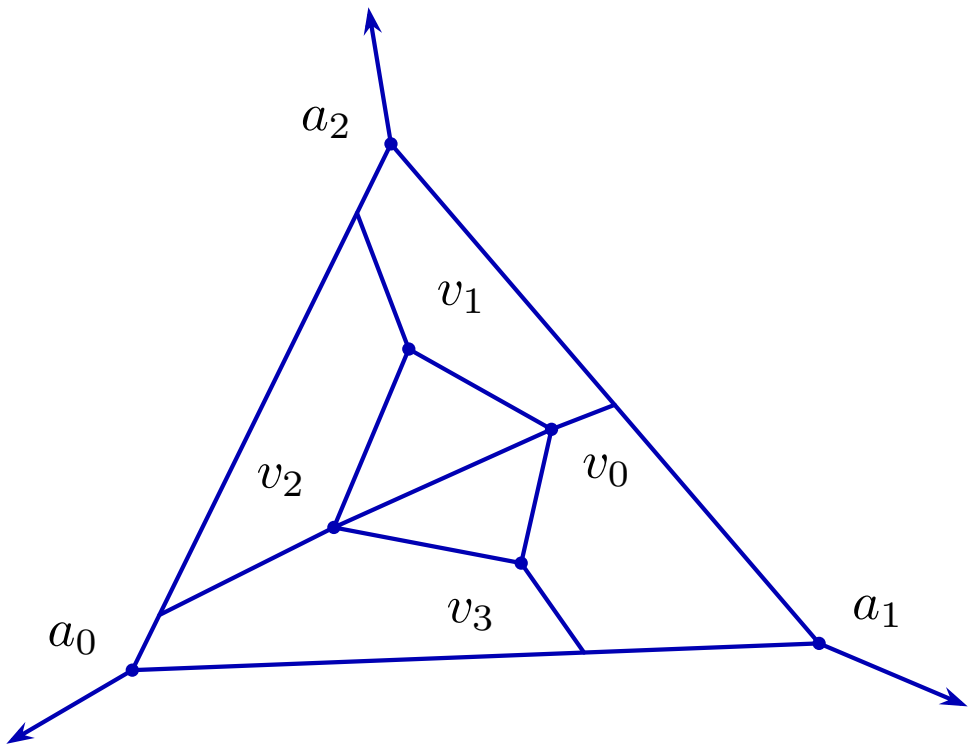

\centering
\nestedfigure
\caption{A nested partition: a 3-wheel partition whose bounded region is refined by a diagonally dissected 4-wheel.}
\label{fig:nested-example}
\end{figure}

Figure~\ref{fig:nested-example} shows a typical  nested construction. 

\medskip

 The KKM theorem of Knaster, Kuratowski, and Mazurkiewicz~\cite{KKM} will be our main tool in Sections~\ref{sec:wheels} and~\ref{sec:diag}. Suppose $\Delta$ is an $n$-simplex whose vertices are labeled $1,\dots,n+1$. For a face $\sigma$ of $\Delta$, write $i\in\sigma$ when the vertex labeled $i$ belongs to $\sigma$. A family of closed sets $A_1,\dots,A_{n+1}\subseteq\Delta$ is a \emph{KKM cover} if for every face $\sigma$ of $\Delta$ we have $\sigma\subseteq \bigcup_{i\in \sigma}A_i$. The KKM theorem asserts that if $A_1,\dots,A_{n+1}$ is a KKM cover then $\bigcap_{i=1}^{n+1} A_i \neq \emptyset.$ We also use the one-dimensional form of the KKM theorem, which is just the intermediate value principle.
Throughout the paper, $[m]=\{1,\dots,m\}$, and
$\pos(u,v)=\{su+tv:s,t\geq0\}$ denotes the positive hull of two vectors.
\medskip

\section{Wheel partitions}\label{sec:wheels}

In this section, we prove Theorem~\ref{thm:wheel}, which states that the family of $n$-wheels is fully disproportionate.

\begin{proof}[Proof of Theorem~\ref{thm:wheel}]
After translating and uniformly rescaling, we may assume that $\supp(\mu)$ is contained in the closed unit disk $D\subset\R^2$. Fix positive numbers $\alpha_1,\dots,\alpha_{n+1}$ summing to $1$.
For some $0<\eps<1/(n+1)$ to be determined later, consider the truncated simplex
\[
\Delta^n_\eps=
\left\{x=(x_1,\dots,x_{n+1})\in\R^{n+1}:\sum_{i=1}^{n+1}x_i=1,\ x_i\ge \eps\right\}.
\]

We use $\Delta^n_\eps$ to parametrize $n$-wheel partitions as follows.  
Let $x\in\Delta^n_\eps$ and set $S(x)=\sum_{j=1}^n x_j=1-x_{n+1}$. For $1\le i\le n$ define
\[
a_i(x)=\frac{\sum_{j=1}^i x_j}{S(x)},
\qquad
p_i(x)=\bigl(\cos(2\pi a_i(x)),\sin(2\pi a_i(x))\bigr),
\]
and put $p_0(x)=p_n(x)=(1,0)$. Thus the points $p_0(x),\dots,p_{n-1}(x)$ are distinct, they occur in counterclockwise order on the unit circle, and the counterclockwise arc from $p_0(x)$ to $p_i(x)$ has length $2\pi a_i(x)$ for $1\leq i<n$. Let
\[
b_x=\frac1n\sum_{i=0}^{n-1}p_i(x)
\]
be their barycenter, and let $u_i(x)=p_i(x)-b_x$ for $0\le i\le n-1$. This translates the points $p_i$ into a set of points with barycenter $0$. 
For $d>0$, define
\[
q_i(x,d)=b_x+d\,u_i(x),
\qquad
Q_x(d)=\conv\{q_0(x,d),\dots,q_{n-1}(x,d)\},
\]
and let
\[
d_x=\min\{d>0: D\subseteq Q_x(d)\}.
\]
Since $b_x$ lies in the interior of $\conv\{p_0(x),\dots,p_{n-1}(x)\}$, the number $d_x$ is finite. That is, $Q_x(d_x)$ takes the polygon formed $\conv\{p_0(x),\dots,p_{n-1}(x)\}$ and dilates it so that it contains the unit disk. The supporting lines of this polygon vary continuously with $x$ and remain at positive distance from $b_x$. The dilation required for each corresponding halfplane to contain $D$ is therefore continuous. Taking the maximum over the sides shows that $x\mapsto d_x$ is continuous on $\Delta^n_\eps$. 

Now we will scale the polygon so that the area of the interior increases continuously with $x_{n+1}$. We define a continuous scaling function $r(x)=x_{n+1}+\chi(x_{n+1})d_x$ where 
\[
\chi(t)=
\begin{cases}
0,&0\le t\le 1/3,\\
3t-1,&1/3<t<2/3,\\
1,&2/3\le t\le 1,
\end{cases}
\]
and set
\[
v_i(x)=b_x+r(x)u_i(x).
\]
Note that since $\sum_{i=0}^{n-1}u_i(x)=0$, the barycenter of the vertices $v_0(x),\dots,v_{n-1}(x)$ is $b_x$.

The $n$-wheel partition corresponding to $x$ consists of the polygon with vertices
$v_0(x),\dots,v_{n-1}(x)$ and the rays
\[
 \{v_i(x)+s(v_i(x)-b_x):s\geq0\},\qquad 0\leq i\leq n-1.
\]
Thus each ray points away from the common barycenter $b_x$
(see Figure~\ref{fig:wheel-construction}).
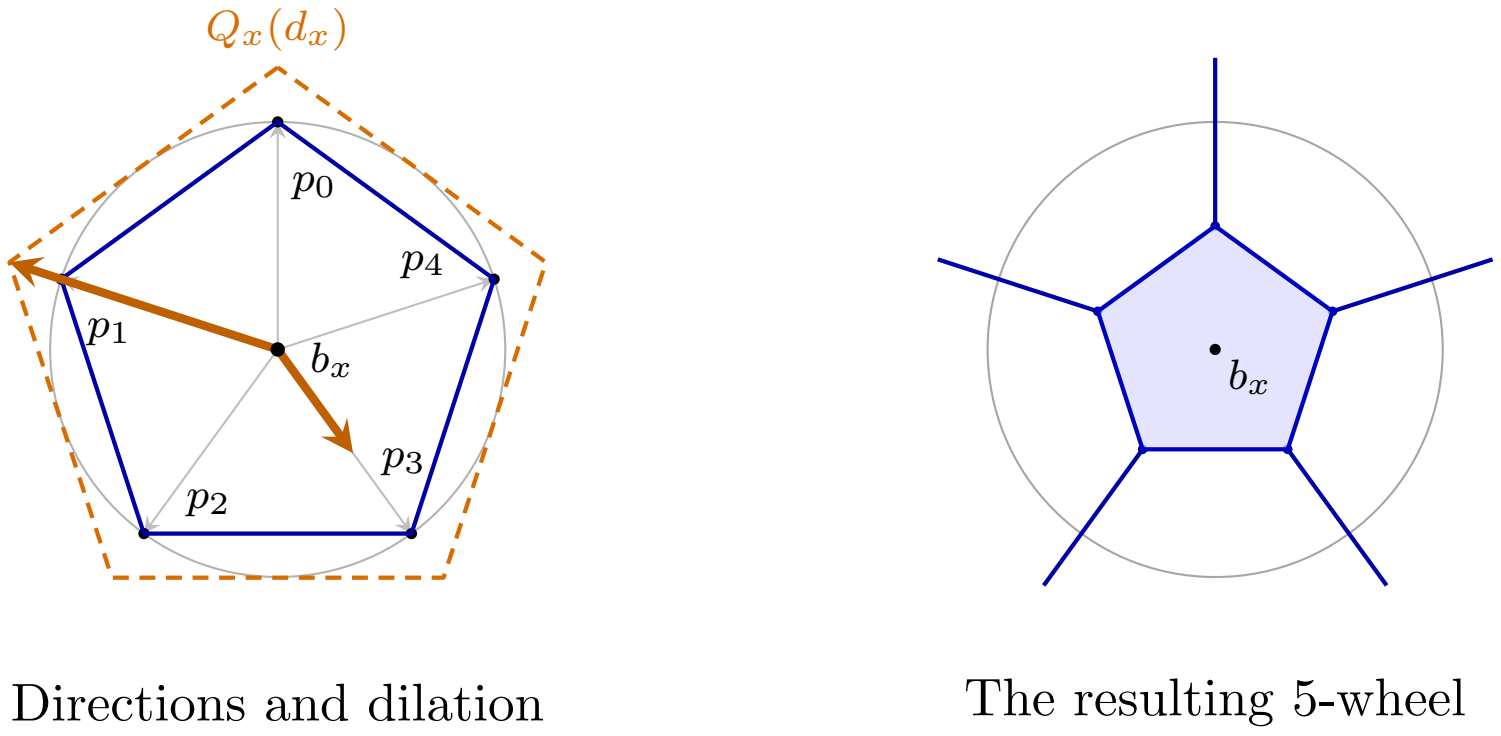
\begin{figure}[htbp]
\centering
\begin{tikzpicture}[scale=1.06,>=stealth,line join=round]
\begin{scope}[shift={(-2.95,0)}]
 \draw[gray!60,thin] (0,0) circle (1.42);
 \foreach \j in {0,...,4}{
  \coordinate (p\j) at (90+72*\j:1.42);
  \coordinate (v\j) at (90+72*\j:.80);
  \coordinate (q\j) at (90+72*\j:1.76);
  \draw[->,gray!50] (0,0)--(p\j);
  \fill (p\j) circle (.035);

 }
 \draw[thick,blue!65!black] (p0)--(p1)--(p2)--(p3)--(p4)--cycle;
 \draw[densely dashed,orange!85!black,thick] (q0)--(q1)--(q2)--(q3)--(q4)--cycle;
 \draw[->,ultra thick,orange!75!black] (0,0)--(q1);
 \draw[->,ultra thick,orange!75!black] (0,0)--(v3);
 \fill (0,0) circle (.045);
 \node[font=\scriptsize,inner sep=.5pt] at (0.230,1.020) {$p_0$};
 \node[font=\scriptsize,inner sep=.5pt] at (-1.050,0.110) {$p_1$};
 \node[font=\scriptsize,inner sep=.5pt] at (-0.430,-0.960) {$p_2$};
 \node[font=\scriptsize,inner sep=.5pt] at (0.790,-0.700) {$p_3$};
 \node[font=\scriptsize,inner sep=.5pt] at (0.910,0.530) {$p_4$};
 \node[font=\scriptsize,inner sep=.5pt] at (0.340,-0.065) {$b_x$};
 \node[font=\small] at (0,-2.20) {Directions and dilation};
 \node[font=\scriptsize,text=orange!85!black] at (0,2.00) {$Q_x(d_x)$};
\end{scope}
\begin{scope}[shift={(2.9,0)}]
 \draw[gray!70] (0,0) circle (1.42);
 \foreach \j in {0,...,4}{
   \coordinate (w\j) at (90+72*\j:.77);
   \draw[blue!65!black,thick] (w\j)--(90+72*\j:1.82);
   \fill[blue!65!black] (w\j) circle (.03);
 }
 \fill[blue!15,opacity=.7] (w0)--(w1)--(w2)--(w3)--(w4)--cycle;
 \draw[blue!75!black,thick] (w0)--(w1)--(w2)--(w3)--(w4)--cycle;
 \fill (0,0) circle (.035);
 \node[font=\scriptsize,inner sep=.5pt] at (0.220,-0.170) {$b_x$};
 \node[font=\small] at (0,-2.20) {The resulting $5$-wheel};
\end{scope}
\end{tikzpicture}
\caption{The $n$-wheel partition corresponding to $x$. The boundary points $p_i(x)$ determine the barycenter $b_x$ and directions $p_i(x)-b_x$. The dashed polygon $Q_x(d_x)$ contains $D$. A   scale $r(x)$ produces the wheel vertices $v_i(x)=b_x+r(x)(p_i(x)-b_x)$.}
\label{fig:wheel-construction}
\end{figure}

Let $R_{n+1}(x)=\conv\{v_0(x),\dots,v_{n-1}(x)\}$, and for $i\in[n]$ let $R_i(x)$ be the outer unbounded region whose boundary contains the vertices $v_{i-1}(x),v_i(x)$ (here $v_n(x)=v_0(x)$).
The maps $x\mapsto\mu(R_i(x))$ are continuous on $\Delta^n_\eps$. 

\begin{claim}\label{clm:wheel-boundary}
For every $i\in\{1,\dots,n+1\}$,
\[
\lim_{\eps\to0^+}
\sup_{\substack{x\in\Delta^n_\eps\\x_i=\eps}}
\mu(R_i(x))=0.
\]
\end{claim}

The proof of Claim~\ref{clm:wheel-boundary} is given in
Appendix~\ref{app:wheel-boundary-proof}.
\medskip

Choose $\eps>0$ small enough so that on every face $x_i=\eps$ of $\Delta^n_\eps$ we have $\mu(R_i(x))<\alpha_i$.
Claim~\ref{clm:wheel-boundary} ensures that such an $\eps$ can be chosen simultaneously for all regions.
Towards the application of the KKM theorem, for each $i\in\{1,\dots,n+1\}$ define
\[
A_i=\{x\in\Delta^n_\eps:\mu(R_i(x))\ge\alpha_i\}.
\]
Then the sets $A_i$ are closed. We claim that they form a KKM cover of $\Delta^n_\eps$. Indeed, let $\sigma$ be a face of $\Delta^n_\eps$ and let $x\in\sigma$. If $i\notin\sigma$, then $x_i=\eps$, so $\mu(R_i(x))<\alpha_i$ and $x\notin A_i$. On the other hand,
\[
\sum_{i\in\sigma}\mu(R_i(x))
=1-\sum_{i\notin\sigma}\mu(R_i(x))
\geq1-\sum_{i\notin\sigma}\alpha_i
=\sum_{i\in\sigma}\alpha_i,
\]
so for some $i\in\sigma$ we must have $\mu(R_i(x))\geq\alpha_i$, entailing $x\in A_i$. Thus $\sigma\subseteq\bigcup_{i\in\sigma}A_i$.

By the KKM theorem, there exists $x\in\bigcap_{i=1}^{n+1}A_i$. For this $x$, we have $\mu(R_i(x))\geq\alpha_i$ for all $i$. Since $\mu(\R^2)=1$ and $\sum_i\alpha_i=1$, equality holds for every $i$. Hence the $n$-wheel partition corresponding to $x$ realizes the prescribed mass vector $\alpha$.
\end{proof}

\section[Diagonally dissected 4-wheel partitions]{Diagonally dissected $4$-wheel partitions}\label{sec:diag}
We now prove Theorem~\ref{thm:diagonal-intro}, which states that diagonally dissected $4$-wheel partitions are fully disproportionate. Throughout this section, vertex indices and indices of the exterior regions are read modulo four. As before, we assume that $\supp(\mu)$ lies in the closed unit disk $D$.
We construct diagonally dissected $4$-wheel partitions parametrized by the truncated simplex
\[
\Delta^5_\eps=
\{x=(x_1,x_2,x_3,x_4,y_1,y_2)\mid
x_i,y_j\geq\eps,\ x_1+x_2+x_3+x_4+y_1+y_2=1\},
\] with $0<\eps<1/6$ to be determined later. 

Let $x=(x_1,x_2,x_3,x_4,y_1,y_2)\in\Delta^5_\eps $. 
Choose $p_0=(1,0)\in\partial D$ and for $i\in [4]$ choose successive arc lengths
$a_i=\frac{2\pi x_i}{x_1+x_2+x_3+x_4}$.
For $1\leq i\leq3$, let $p_i$ be the point on $\partial D$ at counterclockwise arclength $a_i$ from $p_{i-1}$. The counterclockwise arc from $p_3$ to $p_0$ has length $a_4$.

\begin{figure}[htbp]
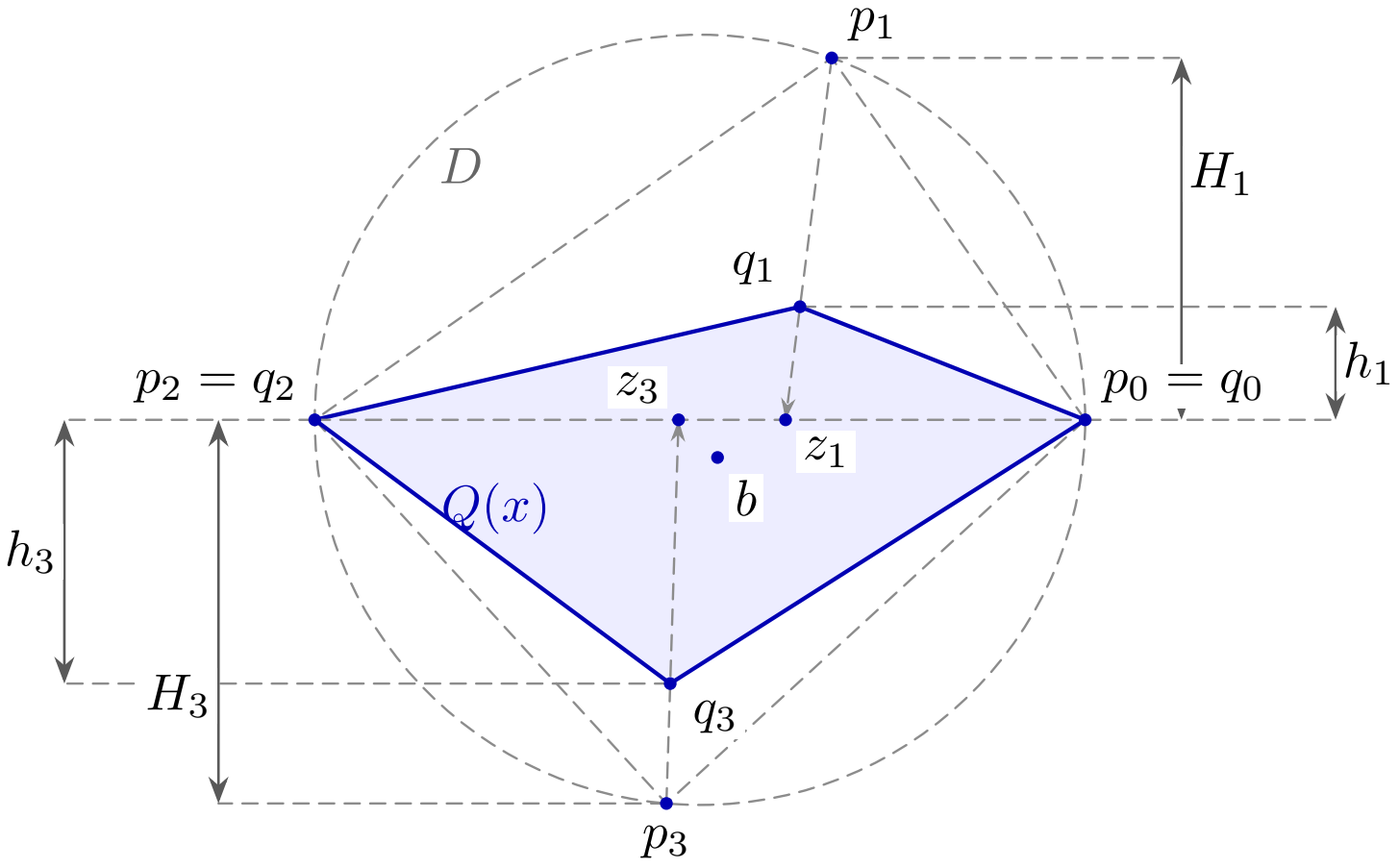

\centering
\qconstructionfigure
\caption{The construction of $Q(x)=\conv\{q_0,q_1,q_2,q_3\}$.
The points $q_0=p_0$ and $q_2=p_2$ remain fixed, while
$q_1\in[z_1,p_1]$ and $q_3\in[z_3,p_3]$. The shaded quadrilateral
has vertex barycenter $b$. The arrows labeled $H_1,H_3$ show the
perpendicular distances of $p_1,p_3$ from the line $p_0p_2$.
The corresponding distances of $q_1,q_3$ are $h_1=\lambda H_1$
and $h_3=\kappa H_3$. The circle and dashed lines are auxiliary.}
\label{fig:flattening-setting}
\label{fig:flattening-heights}
\end{figure}

Let $H_1,H_3$ be the positive distances from $p_1,p_3$ to the line $p_0p_2$, respectively, and define
\[
\lambda=\frac{y_1H_3}{y_1H_3+y_2H_1},
\qquad
\kappa=\frac{y_2H_1}{y_1H_3+y_2H_1},
\qquad
z_1=\frac{a_2p_0+a_1p_2}{a_1+a_2},
\qquad
z_3=\frac{a_4p_2+a_3p_0}{a_3+a_4}.
\]
Set
\[
q_0=q_4=p_0,\qquad
q_1=\lambda p_1+(1-\lambda)z_1,\qquad
q_2=p_2,\qquad
q_3=\kappa p_3+(1-\kappa)z_3,
\]
and let $Q=Q(x)=\conv\{q_0,q_1,q_2,q_3\}$ and $b=(q_0+q_1+q_2+q_3)/4$ (see Figure~\ref{fig:flattening-setting}).
The points $q_1,q_3$ lie in $D$ on opposite sides of the line $p_0p_2$. Their connecting segment therefore crosses the relative interior of $[p_0,p_2]$. Hence $Q$ is a strictly convex quadrilateral and $b\in\intt Q\subseteq\intt D$.

Let $h_1=\lambda H_1$ and $h_3=\kappa H_3$ be the positive distances
of $q_1,q_3$ from the line $p_0p_2$, respectively. Then
\[
\frac{h_1}{h_3}=\frac{y_1}{y_2}.
\]

For all $r>0$, we define $P(r)=b+r(Q-b)$, which is a quadrilateral homothetic to $Q$ with barycenter $b$ and vertices $v_i=b+r(q_i-b)$.
Choose $r(x)>0$ uniquely by requiring
\[
\area\bigl(D\cap P(r(x))\bigr)=\pi(y_1+y_2).
\]
Since $b\in\intt Q\cap\intt D$, the sets $P(r)$ increase with $r$, and
$\area(D\cap P(r))$ increases continuously and strictly from $0$ to $\pi$ until $P(r)$ contains $D$.
Since $0<y_1+y_2<1$, the required $r(x)$ exists and is unique.
The same monotonicity and continuity show that $r(x)$ depends continuously on $x$.
Write $P(x)=P(r(x))$. Let $v_i(x)=b+r(x)(q_i-b)$ be the vertices of $P(x)$. This dilates $Q(x)$ into a quadrilateral whose interior contains a $(y_1+y_2)$-proportion of the area of the unit disk.

\begin{figure}[htbp]
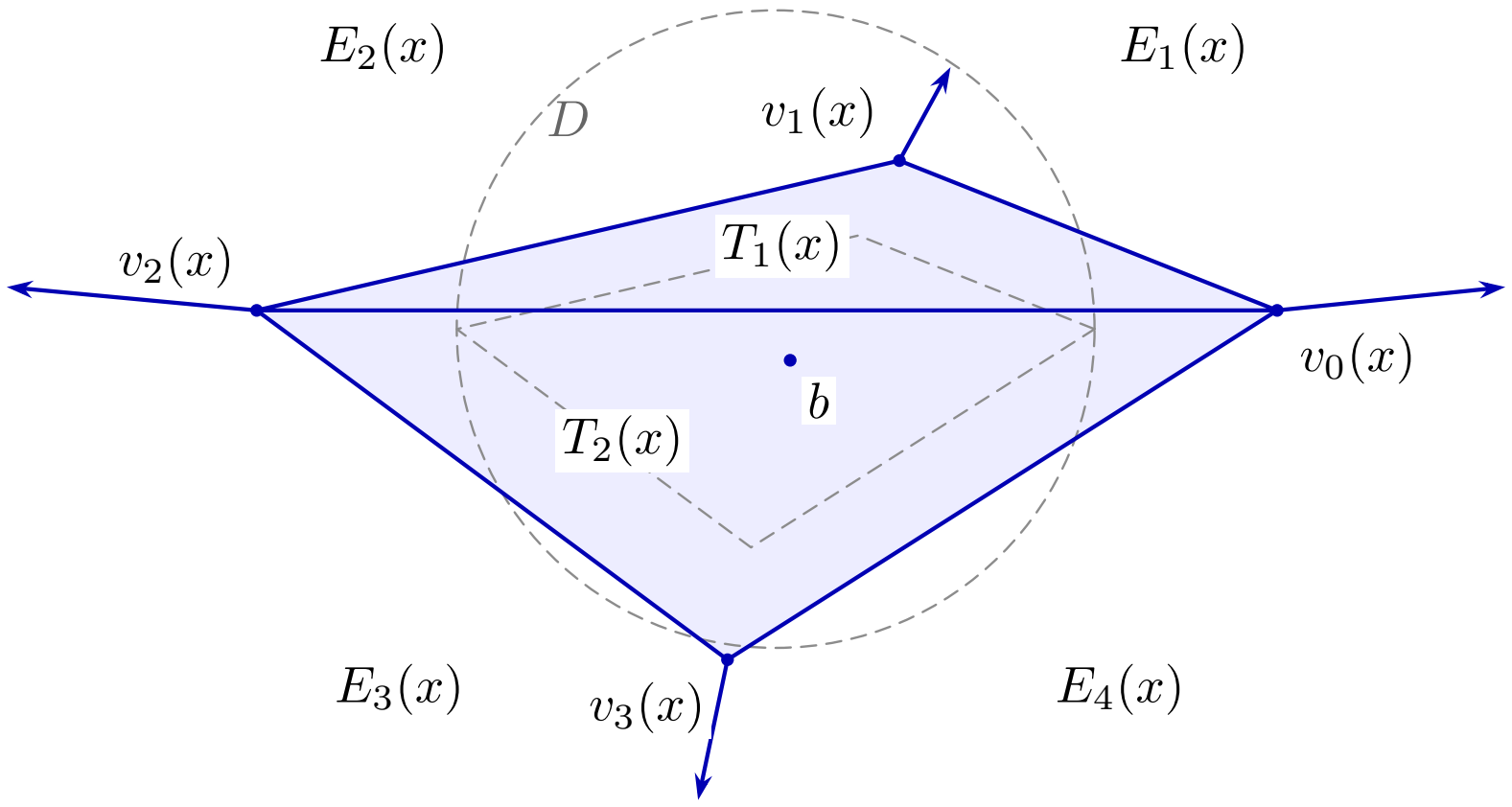

\centering
\pconstructionfigure
\caption{The construction of $P(x)=b+r(x)(Q(x)-b)$, illustrated with
$r(x)>1$. The dashed quadrilateral is $Q(x)$, and the shaded
quadrilateral is $P(x)$. Each vertex $v_i(x)$ lies on the ray from
$b$ through $q_i$. The diagonal $[v_0(x),v_2(x)]$ divides $P(x)$
into $T_1(x)$ and $T_2(x)$. The four rays starting at $v_i(x)$ and
pointing away from $b$ determine $E_1(x),\dots,E_4(x)$.
The dashed circle bounds $D$.}
\label{fig:P-construction}
\end{figure}

The diagonally dissected $4$-wheel partition corresponding to $x$ has two bounded regions
\[
T_1(x)=\conv\{v_0(x),v_1(x),v_2(x)\},\qquad
T_2(x)=\conv\{v_0(x),v_2(x),v_3(x)\}
\]
and four unbounded regions $E_1(x),\dots,E_4(x)$ defined by
\[
E_i(x)=
\{b+s(v_{i-1}(x)-b)+t(v_i(x)-b):s,t\geq0,\ s+t\geq1\}.
\]
Thus $E_i(x)$ is the exterior region bounded by $[v_{i-1}(x),v_i(x)]$ and the two rays starting at its endpoints and pointing away from $b$ (see Figure~\ref{fig:P-construction}).

Again we have that for each fixed $\eps>0$, the six functions
\[
\begin{aligned}
\Delta^5_\eps&\longrightarrow\R,&
x&\longmapsto\mu(E_i(x))&& (1\leq i\leq4),\\
\Delta^5_\eps&\longrightarrow\R,&
x&\longmapsto\mu(T_j(x))&& (j=1,2)
\end{aligned}
\]
are continuous. 
\begin{lemma}\label{lem:boundary}
For every $\eta>0$ there exists $\eps_0>0$ such that, whenever
$0<\eps<\eps_0$ and $x\in\Delta^5_\eps$, we have
$\mu(E_i(x))<\eta$ for every $i\in\{1,2,3,4\}$ satisfying
$x_i=\eps$, and $\mu(T_j(x))<\eta$ for every $j\in\{1,2\}$
satisfying $y_j=\eps$.
\end{lemma}

The proof of Lemma~\ref{lem:boundary} is given in Appendix~\ref{app:boundary-proof}.
By Lemma~\ref{lem:boundary}, we may choose $\eps>0$ small enough
that $\mu(E_i(x))<\alpha_i$ whenever $x_i=\eps$, for $i\in[4]$,
and $\mu(T_j(x))<\beta_j$ whenever $y_j=\eps$, for $j\in[2]$.
As in the proof of Theorem~\ref{thm:wheel}, the KKM theorem then
provides a point $x\in\Delta^5_\eps$ whose corresponding
diagonally dissected $4$-wheel partition
$(E_1(x),E_2(x),E_3(x),E_4(x),T_1(x),T_2(x))$
realizes the prescribed masses in Theorem~\ref{thm:diagonal-intro}.

\section{Cobweb partitions}\label{sec:cobweb}

In this section we prove Theorem~\ref{thm:cobweb-intro}, which addresses cobweb partitions. We also show that the family of cobweb partitions are not fully disproportionate. Throughout this section, indices are
read modulo four. We first
assume that $\mu$ has a smooth density that is positive everywhere.
The proof for a general absolutely continuous probability measure
will follow by approximation.

Let two lines intersect at a point $w$, and let their unit ray
directions, in counterclockwise order, be
$e_0,e_1,e_2=-e_0,e_3=-e_1$.  For positive numbers $r_0,r_1,r_2,r_3$, define
$v_i=w+r_i e_i$.  For $i\in \{0,1,2,3\}$ let  $$
T_i=\conv\{w,v_i,v_{i+1}\}$$ 
and 
\[
E_i=\{w+se_i+te_{i+1}: s,t\ge 0,\ s/r_i+t/r_{i+1}\ge 1\}.
\]
Then $(T_0,\dots,T_3,E_0,\dots, E_3)$  forms
a cobweb partition. Our goal is to choose the two lines and numbers $r_i$ so that $\mu(T_i)=c/4$ and
$\mu(E_i)=(1-c)/4$ for every $i$.

We call a pair of lines a \emph{quartering pair} (with respect to the given measure $\mu$)  if each of the four regions they divide the plane into has  measure $1/4$.  Existence follows from the ham sandwich theorem~\cite{StoneTukey}. The following lemma also gives the uniqueness and continuity needed below. The key idea of its proof is well-known, see for instance Lemma 3.1 in \cite{YaoRange}.

\begin{lemma}\label{lem:quartering}
Let $\mu$ be an absolutely continuous probability measure on $\R^2$ with a smooth density that is positive everywhere. For every oriented line direction $\theta$ there is a unique line $L_\theta$ with that direction that bisects $\mu$, and there is a unique second bisecting line $M_\theta$ such that the four regions of the pair $(L_\theta,M_\theta)$ all have measure $1/4$. The quartering pairs $(L_\theta,M_\theta)$ depend continuously on $\theta$.
\end{lemma}

\begin{proof}
For a fixed direction, translating a parallel line makes the mass of one
of its halfplanes vary continuously and strictly from $0$ to $1$.
Thus there is a unique bisecting line. Its position depends continuously
on the direction, by continuity of halfplane masses and uniqueness.

Fix this bisector and choose coordinates in which it is $\{y=0\}$.
For each $a\in\R$, let $b_+(a)$ and $b_-(a)$ be the unique numbers satisfying
\[
\mu\bigl(\{y>0,\ x-ay\leq b_+(a)\}\bigr)=\frac14,
\qquad
\mu\bigl(\{y<0,\ x-ay\leq b_-(a)\}\bigr)=\frac14.
\]
The functions $b_+$ and $b_-$ are continuous. Positivity of the density
implies that $b_+$ is strictly decreasing and $b_-$ is strictly increasing.
Moreover, $b_+(a)-b_-(a)$ tends to $+\infty$ as $a\to-\infty$
and to $-\infty$ as $a\to+\infty$.
There is therefore a unique $a$ for which $b_+(a)=b_-(a)$.
The line $x=ay+b_+(a)$ is the required partner.

The halfplane masses used above also depend continuously on the original
bisector. Continuity and uniqueness of $b_\pm(a)$, and then of the zero
of $b_+(a)-b_-(a)$, show that the partner depends continuously on the
original direction.
\end{proof}

 Fix a quartering pair, with
intersection point $w$ and ray directions $e_0,e_1,e_2,e_3$. For $r=(r_0,r_1,r_2,r_3)$ with $r_i\ge 0$ let 
\[
t_i(r)=\mu\bigl(\conv\{w,w+r_ie_i,w+r_{i+1}e_{i+1}\}\bigr).
\]
Note that $t_i(r) = \mu(T_i)$ for the corresponding cobweb partition. For $r_i,r_{i+1}>0$, the function $t_i(r)$ is strictly increasing in either variable when the other is fixed.
For $r\in(0,\infty)^4$, set
\begin{align*}
h_1(r)&=r_0+r_2-r_1-r_3,\\
h_0(r)&=\log r_0+\log r_2-\log r_1-\log r_3.
\end{align*}
The condition $h_1(r)=0$ means that the  quadrilateral defining the corresponding cobweb has
equal  diagonal lengths. The condition $h_0(r)=0$ means
$r_0r_2=r_1r_3$, which is equivalent to cyclicity of the quadrilateral by the intersecting-chords theorem and its converse. We impose only one of these
conditions at a time. 

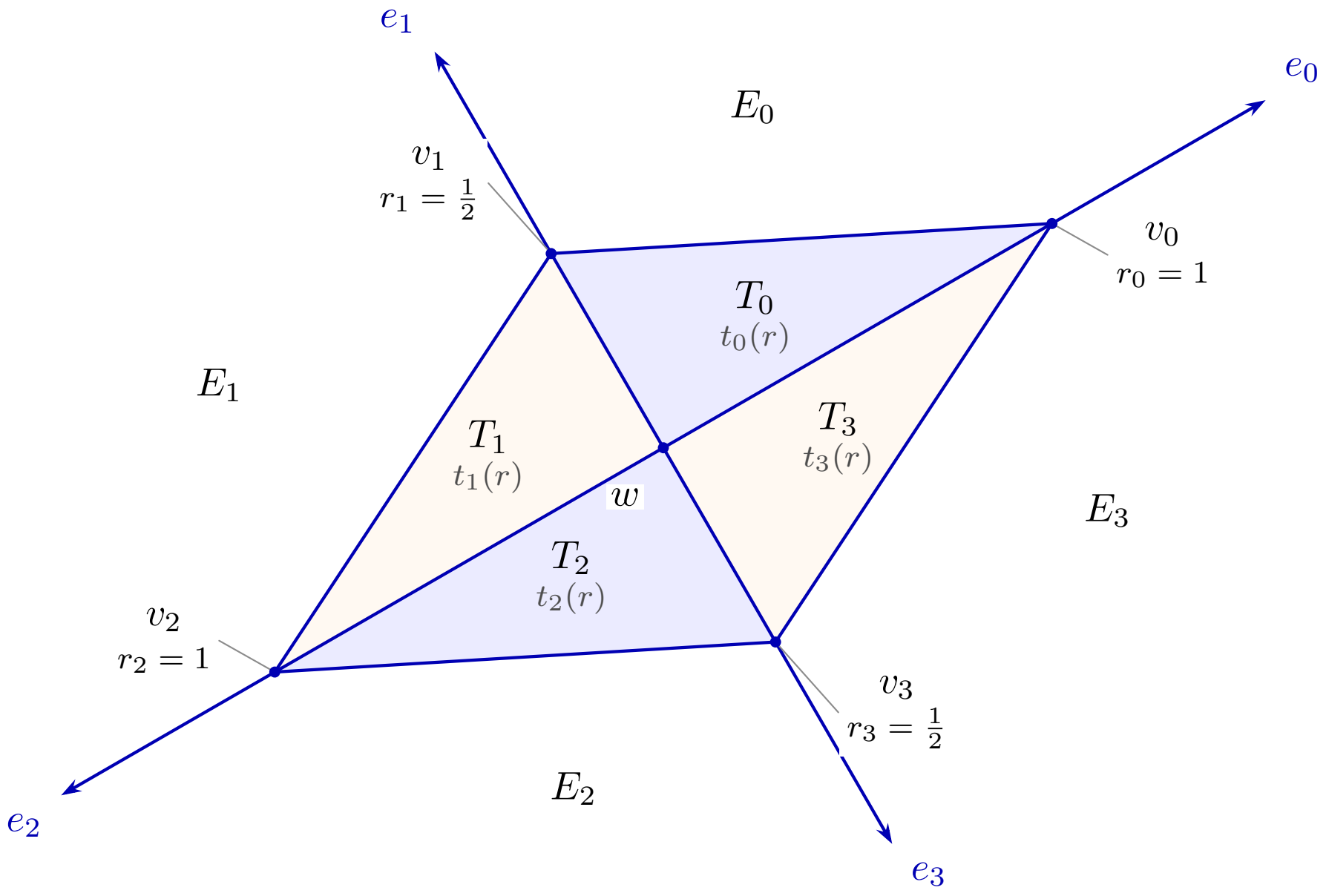
\begin{figure}[htbp]
\centering
\begin{tikzpicture}[x=4cm,y=4cm,line cap=round,line join=round,
  font=\small,
  vertex label/.style={font=\small,align=center,fill=white,inner sep=2pt},
  label leader/.style={draw=black!45,line width=.4pt},
  mass label/.style={font=\scriptsize,text=black!70}]
\coordinate (w) at (0,0);
\coordinate (v0) at (30:1);
\coordinate (v1) at (120:.5);
\coordinate (v2) at (210:1);
\coordinate (v3) at (300:.5);
\fill[blue!8] (w)--(v0)--(v1)--cycle;
\fill[orange!5] (w)--(v1)--(v2)--cycle;
\fill[blue!8] (w)--(v2)--(v3)--cycle;
\fill[orange!5] (w)--(v3)--(v0)--cycle;
\draw[partition boundary] (v0)--(v1)--(v2)--(v3)--cycle;
\draw[partition boundary] (v0)--(v2);
\draw[partition boundary] (v1)--(v3);
\draw[partition ray] (v0)--(30:1.55)
  node[above right=1pt,text=blue!70!black] {$e_0$};
\draw[partition ray] (v1)--(120:1.02)
  node[above left=1pt,text=blue!70!black] {$e_1$};
\draw[partition ray] (v2)--(210:1.55)
  node[below left=1pt,text=blue!70!black] {$e_2$};
\draw[partition ray] (v3)--(300:1.02)
  node[below right=1pt,text=blue!70!black] {$e_3$};
\node at (.205,.335) {$T_0$};
\node[mass label] at (.205,.245) {$t_0(r)$};
\node at (-.390,.025) {$T_1$};
\node[mass label] at (-.390,-.065) {$t_1(r)$};
\node at (-.205,-.245) {$T_2$};
\node[mass label] at (-.205,-.335) {$t_2(r)$};
\node at (.390,.065) {$T_3$};
\node[mass label] at (.390,-.025) {$t_3(r)$};
\node at (.20,.76) {$E_0$};
\node at (-.99,.14) {$E_1$};
\node at (-.20,-.76) {$E_2$};
\node at (.99,-.14) {$E_3$};
\draw[label leader] (v0)--(.99,.43);
\node[vertex label,anchor=west] at (.99,.43)
  {$v_0$\\[-1pt]{\scriptsize $r_0=1$}};
\draw[label leader] (v1)--(-.39,.59);
\node[vertex label,anchor=east] at (-.39,.59)
  {$v_1$\\[-1pt]{\scriptsize $r_1=\frac12$}};
\draw[label leader] (v2)--(-.99,-.43);
\node[vertex label,anchor=east] at (-.99,-.43)
  {$v_2$\\[-1pt]{\scriptsize $r_2=1$}};
\draw[label leader] (v3)--(.39,-.59);
\node[vertex label,anchor=west] at (.39,-.59)
  {$v_3$\\[-1pt]{\scriptsize $r_3=\frac12$}};
\foreach \v in {w,v0,v1,v2,v3}
  {\fill[blue!70!black] (\v) circle (1.4pt);}
\node[fill=white,inner sep=1pt] at (-.085,-.11) {$w$};
\end{tikzpicture}
\caption{A quartering pair and its cobweb, illustrated with
$r=(1,1/2,1,1/2)$. The two complete lines meet at $w$; their
unit ray directions are $e_i$, and $v_i=w+r_i e_i$, so
$r_i=|v_i-w|$. The shaded triangles are $T_i$, with masses
$t_i(r)=\mu(T_i)$, and the unbounded regions are $E_i$.
Each sector $T_i\cup E_i$ has mass $1/4$; indices are read modulo four.}
\label{fig:quartering-cobweb-radii}
\end{figure}

\begin{lemma}\label{lem:balanced}
Fix $p\in\{0,1\}$. For  every fixed quartering pair and $c\in(0,1)$ there exists a unique vector  $r=(r_0,r_1,r_2,r_3)$ satisfying $r_i>0$ for all $i$ and 
\[
h_p(r)=0,
\qquad
t_0(r)=t_2(r),
\qquad
t_1(r)=t_3(r),
\text{~~~and~~~}
\sum_{i=0}^3 t_i(r)=c.
\]
Moreover, $r$ depends continuously on the quartering pair and on $c$.
\end{lemma}

\begin{proof}
Fix $c\in(0,1)$. We first prove the existence of $r$, and then show uniqueness
and continuous dependence on the quartering pair and on $c$.
For $p=1$ write
\[
r(x,y)=(r_0(x,y),r_1(x,y),r_2(x,y),r_3(x,y)):=R(x,y,1-x,1-y),\qquad 0<x,y<1,
\]
and for $p=0$ write
\[
r(x,y)=(r_0(x,y),r_1(x,y),r_2(x,y),r_3(x,y)):=R(e^x,e^y,e^{-x},e^{-y}),\qquad x,y\in\R,
\]
where, for each fixed $(x,y)$, $R=R(x,y)>0$ is the unique factor such that
$\sum_{i=0}^3t_i(r(x,y))=c$.
Such a unique $R$ exists because as $R$ increases from $0$ to infinity,  $\sum_{i=0}^3t_i(r(x,y))$ increases continuously and
strictly from $0$ to $1$.
This also shows that $R$ depends continuously on $(x,y)$.
Define
\[
F_1(r(x,y))=t_0(r(x,y))+t_3(r(x,y))-c/2,
\qquad
F_2(r(x,y))=t_0(r(x,y))+t_1(r(x,y))-c/2.
\]
We will use two observations. Along any sequence of positive vectors
$r$, 
\begin{equation}\label{eq:rito0}
\textrm{if } r_i\to0, \textrm{ then }
t_{i-1}(r)+t_i(r)
\le
\mu\left(\left\{w+se_i+te_{i+1}:
0\le s\le r_i,\ t\in\R\right\}\right)\longrightarrow0.
\end{equation}
The limit is zero because these strips shrink to a line, which has $\mu$-measure zero.
Also, 
\begin{equation}\label{eq:ritoinfinity}
t_i(r)\to1/4 \textrm{ if and only if both }r_i,r_{i+1}\to\infty.
\end{equation}
Indeed, if both tend to infinity, the triangles approach
$w+\pos(e_i,e_{i+1})$, whose measure is $1/4$.
If, for example, $r_i\le M$ along a subsequence, then
\[
t_i(r)\le\frac14-
\mu\left(\left\{w+se_i+te_{i+1}:s>M,\ t>0\right\}\right)
<\frac14,
\]
where the subtracted quantity is positive (by the assumptions on $\mu$) and independent of $r$.
The same argument applies to $r_{i+1}$.

Let $(\partial_-,\partial_+)=(0,1)$ when $p=1$, and
$(\partial_-,\partial_+)=(-\infty,+\infty)$ when $p=0$.
For each fixed $y$, we claim that $F_1(r(x,y))$ has a unique zero
as a function of $x$.
Indeed, first note that $F_1(r(x,y))$  is strictly increasing in $x$. To see this, compare
$x'<x''$ and their corresponding scales $R',R''$.
If $R''\ge R'$, then $r_0$ increases strictly and $r_1,r_3$
do not decrease, so $t_0+t_3$ increases strictly.
If $R''<R'$, then $r_2,r_1,r_3$ decrease, so $t_1+t_2$
decreases strictly. Since $\sum_i t_i=c$, in either case
$F_1=t_0+t_3-c/2$ increases strictly.
We next show that $F_1(r(x,y))<0$ for $x$ sufficiently close to
$\partial_-$. Otherwise, there is a sequence $x\to\partial_-$
with $t_0+t_3\ge c/2$. By~\eqref{eq:rito0}, $r_0$ is bounded
away from zero. The formulas for $r(x,y)$ then give $R\to\infty$,
and, since $y$ is fixed, $r_1,r_2,r_3\to\infty$. Thus
\[
F_1(r(x,y))=\frac c2-t_1(r(x,y))-t_2(r(x,y))
\longrightarrow\frac{c-1}{2}<0,
\]
a contradiction. Similarly, if $F_1\le0$ along a sequence
$x\to\partial_+$, then $t_1+t_2\ge c/2$, so $r_2$ is bounded
away from zero. This gives $r_0,r_1,r_3\to\infty$ and
$F_1\to(1-c)/2>0$, again a contradiction.

The intermediate value theorem and strict monotonicity therefore
give a unique $x=x(y)$ such that
$
F_1(r(x(y),y))=0.
$
Moreover, the function $x(y)$ is continuous: if $\partial_-<a<x(y_0)<b<\partial_+$, the strict
inequalities $F_1(r(a,y_0))<0<F_1(r(b,y_0))$ persist for $y$
sufficiently close to $y_0$, so $a<x(y)<b$.
Since $a,b$ may be chosen arbitrarily close to $x(y_0)$, this
proves continuity.

We now show that the continuous function
$y\longmapsto F_2(r(x(y),y))$ has a zero.
Suppose that $y\to\partial_-$ along a sequence on which $F_2\ge0$.
Since $F_1=0$ and $\sum_i t_i=c$, we have
\[
t_0+t_3=t_1+t_2=c/2,\qquad
t_0+t_1\ge c/2,
\]
and hence $t_1\ge t_3$ and $t_0\ge t_2$.
The inequality $t_0+t_1\ge c/2$ implies that $r_1$ is bounded
away from zero by~\eqref{eq:rito0}. Thus $R\to\infty$ and $r_3\to\infty$.
Moreover, $r_0+r_2=R$ when $p=1$, and $r_0r_2=R^2$ when
$p=0$, so, after passing to a subsequence, either $r_0\to\infty$
or $r_2\to\infty$.
If $r_0\to\infty$, then $t_3\to1/4$, and $t_1\ge t_3$ forces
$t_1\to1/4$. Then~\eqref{eq:ritoinfinity} gives
$r_1,r_2\to\infty$.
If $r_2\to\infty$, then $t_2\to1/4$, and $t_0\ge t_2$ similarly
forces $r_0,r_1\to\infty$.
In either case all four $t_i$ tend to $1/4$, contradicting
$\sum_i t_i=c<1$.
Thus $F_2(r(x(y),y))<0$ for $y$ sufficiently close to $\partial_-$.
If $y\to\partial_+$ along a sequence with $F_2\le0$, then instead
$t_2+t_3\ge c/2$, $t_1\le t_3$, and $t_0\le t_2$.
Thus $r_3$ is bounded away from zero, $R\to\infty$, and
$r_1\to\infty$. The same two cases for $r_0,r_2$ again force
all four $r_i$ to tend to infinity, contradicting $c<1$.
Hence $F_2(r(x(y),y))>0$ for $y$ sufficiently close to $\partial_+$.
By the intermediate value theorem, there is a $y_0$ such that
\[
F_1(r(x(y_0),y_0))=F_2(r(x(y_0),y_0))=0.
\]
Thus at $r=r(x(y_0),y_0)$ we have $t_1(r)=t_3(r)$ and
$t_0(r)=t_2(r)$ as needed, proving existence for every $c\in(0,1)$.

\medskip
We now prove uniqueness.
Suppose that $r=(r_0,r_1,r_2,r_3)$ and
$r'=(r'_0,r'_1,r'_2,r'_3)$ both satisfy all the equations in the statement of the lemma, including $h_p(r)=h_p(r')=0$.
Then there must exist $\delta$ such that
\[
\begin{aligned}
t_0(r)-t_0(r')&=\delta,&
t_1(r)-t_1(r')&=-\delta,\\
t_2(r)-t_2(r')&=\delta,&
t_3(r)-t_3(r')&=-\delta.
\end{aligned}
\]

Without loss of generality $\delta\ge 0$. If $\delta>0$,  since each $t_i$ is strictly
increasing in both arguments, we must have
\[
\begin{array}{ll}
r_0>r'_0\ \text{or}\ r_1>r'_1,
&
r_1<r'_1\ \text{or}\ r_2<r'_2,\\
r_2>r'_2\ \text{or}\ r_3>r'_3,
&
r_3<r'_3\ \text{or}\ r_0<r'_0.
\end{array}
\]
If $r_0=r'_0$, the inequalities $t_0(r)>t_0(r')$, $t_1(r)<t_1(r')$, and $t_2(r)>t_2(r')$ successively force $r_1>r'_1$, $r_2<r'_2$, and $r_3>r'_3$. This contradicts $t_3(r)<t_3(r')$. Hence $r_0\ne r'_0$.
Thus if $r_0>r'_0$, strict monotonicity forces 
\begin{equation}\label{eq:rs}
    r_0>r'_0,\quad r_1<r'_1,\quad
r_2>r'_2,\quad r_3<r'_3,
\end{equation}
and if $r_0<r'_0$ the four inequalities in (\ref{eq:rs}) are reversed.

If $\delta=0$ , then $t_i(r)=t_i(r')$ for every $i$.
If $r_0=r'_0$, strict monotonicity gives
$r_i=r'_i$ for all $i$, as needed. Otherwise, if $r_0>r'_0$, the equalities
$t_i(r)=t_i(r')$ for all $i$ and strict monotonicity force (\ref{eq:rs}) again,
and if $r_0<r'_0$, the latter four inequalities are reversed.

Thus in every case with $r\ne r'$, we obtain either
(\ref{eq:rs}) or its reverse. 
 But now observe that for either $p\in\{0,1\}$, (\ref{eq:rs}) contradicts $h_p(r)=h_p(r')=0$. Hence $r=r'$, proving uniqueness.

\medskip

We finally prove continuous dependence on the quartering pair and on $c$.
Recall that the equation $h_p(r)=0$ implies
$r_0+r_2=r_1+r_3$ when $p=1$, and
$r_0r_2=r_1r_3$ when $p=0$.
Consider the map
\[
r\longmapsto
\left(h_p(r),\,t_0(r)-t_2(r),\,t_1(r)-t_3(r),\,
\sum_{i=0}^3t_i(r)\right)
\]
on $(0,\infty)^4$. The Jacobian of this map is nonsingular.
Indeed, if a vector $v$ belongs to its kernel, then for some
$\delta\in\R$,
\[
Dt_0(r)[v]=Dt_2(r)[v]=\delta,
\qquad
Dt_1(r)[v]=Dt_3(r)[v]=-\delta.
\]
The partial derivatives of $t_i$ with respect to $r_i$ and
$r_{i+1}$ are positive. Thus, as in the uniqueness argument,
either $v=0$, or $v_0,v_2$ have one strict sign and $v_1,v_3$
have the opposite strict sign. In the latter case,
\[
Dh_p(r)[v]
 =v_0r_0^{p-1}-v_1r_1^{p-1}
  +v_2r_2^{p-1}-v_3r_3^{p-1}\ne0,
\]
a contradiction.
Since the density is smooth, the quantities $t_i(r)$ depend smoothly
on $r$, on $w$, and on the directions $e_0,e_1$.
The implicit function theorem therefore gives local continuous
dependence of $r$ on $c$ and on the quartering pair.
By uniqueness, these local solutions are the solutions constructed
above, proving the claimed continuity.
\end{proof}

We are now prepared to prove Theorem~\ref{thm:cobweb-intro}.

\begin{proof}[Proof of Theorem~\ref{thm:cobweb-intro}]
Fix $c\in(0,1)$ and one of the two normalizations, $h_0$ or $h_1$. Start with an
ordered quartering pair. Label the rays continuously so that the second ray lies counterclockwise between the first ray and its opposite. Increase the direction of the first ray continuously until it reaches the initial second ray. By Lemma~\ref{lem:quartering}, the partner line varies
continuously and ends at the initial first line. Thus the final
physical pair is the initial one, with its four rays relabeled
cyclically by one step. Lemma~\ref{lem:balanced} gives a unique,
continuously varying balanced quadrilateral along this motion.
Its inner mass vector has the form
\[
(u,c/2-u,u,c/2-u).
\]
After one full step, the same physical quartering pair reappears but with its ray labels cyclically shifted by one. The normalizations are invariant under this relabeling, and uniqueness implies that the corresponding balanced quadrilateral is likewise cyclically relabeled. Therefore the continuous function $g=u-(c/2-u)=2u-c/2$ has endpoint values that are negatives of each other. By the one-dimensional intermediate value principle there is a quartering pair for which $g=0$. At that pair all four inner triangle masses equal $c/4$, and since each sector has total mass $1/4$, all four outer masses equal $(1-c)/4$.

If the normalization is $h_1=0$, the central quadrilateral has equal diagonals. If the normalization is $h_0=0$, then $r_0r_2=r_1r_3$, so the quadrilateral is cyclic.

It remains to remove the smoothness and positivity assumptions.
To this end, we approximate the density by smooth, everywhere-positive
densities and pass to a limit of the corresponding partitions.

Let $\mu_j$ be smooth, everywhere-positive approximations converging to
$\mu$ in total variation, obtained, for example, by convolution with
Gaussian kernels of variance tending to zero. Fix $p\in\{0,1\}$, and
for each $j$ choose a cobweb from the preceding argument with this
normalization. Write its lines as $L_j,M_j$, their intersection as
$w_j$, and its ray directions and lengths as $e_{i,j}$ and $r_{i,j}$.
Its regions satisfy
\[
\mu_j(T_{i,j})=\frac c4,\qquad
\mu_j(E_{i,j})=\frac{1-c}{4}.
\]

Tightness bounds the offsets of $L_j,M_j$, since each line bisects
$\mu_j$. Passing to a subsequence, both lines converge. Their limits
cannot be parallel or coincident: one of the four intersections of their closed
halfplanes would then have empty interior and hence $\mu$-measure
zero, contradicting its prescribed mass $1/4$.
Here convergence of the lines, and hence the regions they define, 
together with total variation convergence, gives convergence of these
masses. Thus the limiting lines intersect in a unique point, and, with consistent labels,
$w_j\to w$ and $e_{i,j}\to e_i$.

No $r_{i,j}$ can tend to zero along a subsequence. The adjacent triangles
would lie in strips whose widths tend to zero and whose positions and
directions converge. Absolute continuity and total variation convergence
would force their masses to tend to zero, contradicting $c/4>0$.
Thus all the lengths are bounded away from zero. If some length is
unbounded, pass to a subsequence and relabel cyclically so that
$r_{0,j}\to\infty$. The normalization gives either
\[
r_{1,j}+r_{3,j}=r_{0,j}+r_{2,j}
\qquad\text{or}\qquad
r_{1,j}r_{3,j}=r_{0,j}r_{2,j}.
\]
The lower bounds on the lengths then force, on a further subsequence,
either $r_{1,j}\to\infty$ or $r_{3,j}\to\infty$.
Consequently $T_{0,j}$ or $T_{3,j}$ approaches its entire limiting
sector. Convergence of the regions
and total variation convergence would give limiting mass $1/4$,
contradicting its fixed mass $c/4<1/4$. 

The lengths are therefore also bounded above. After passing to a further
subsequence, all four converge to finite positive limits, giving a
genuine cobweb. Again, the regions of the cobweb partitions converge, so absolute continuity and total variation convergence
give the required limiting masses.  The equation $h_p=0$ is preserved
in the limit, and hence so is the chosen equal-diagonal or cyclic
condition.
\end{proof}

Although Theorem~\ref{thm:cobweb-intro} gives an infinite family $S$ such that cobwebs are $S$-disproportionate, cobwebs are not fully disproportionate.

\begin{proposition}\label{prop:cobweb-not-disproportionate}
The family of cobweb partitions is not fully disproportionate, even for the uniform probability measure on the unit disk.
\end{proposition}

\begin{proof}
Prescribe inner masses in cyclic order as
\[
\left(\frac1{16},\frac1{16},\frac1{16},\frac18\right),
\]
and prescribe the corresponding outer masses by subtraction from $1/4$ in each sector. If a cobweb realized these masses in the unit disk, then each sector would have total mass $1/4$, so the two defining lines would have to be perpendicular diameters. Let $F(a,b)$ be the mass of the triangle in one quadrant with intercepts $a$ and $b$. Symmetry gives $F(a,b)=F(b,a)$, and $F$ is strictly increasing in each variable while below $1/4$. From
\[
F(r_0,r_1)=F(r_1,r_2)=1/16
\]
we obtain $r_0=r_2$, and then
\[
\frac{1}{16}=F(r_2,r_3)=F(r_0,r_3)=F(r_3,r_0)=\frac{1}{8},
\]
contradicting the prescribed values.
\end{proof}

\section{Nested partitions}\label{sec:nesting}

One advantage of fully disproportionate families is that they can be combined recursively. A region produced at one stage carries the restriction of the original measure and can therefore be refined by a partition from another fully disproportionate family. The refining family need not be the same as the family used in the previous step.

\begin{lemma}\label{lem:refine}
Let $\mu$ be a finite absolutely continuous measure on $\R^2$ with bounded support, let $(C_1,\dots,C_r)$ be a convex partition of $\R^2$, and suppose that $\mu(C_i)>0$. Let $\mathcal F$ be a fully disproportionate family of convex partitions into $m$ labeled regions. If $\gamma_1,\dots,\gamma_m>0$ satisfy
\[
\gamma_1+\cdots+\gamma_m=\mu(C_i),
\]
then $C_i$ can be replaced by convex regions $C_{i,1},\dots,C_{i,m}$ such that
\[
\mu(C_{i,j})=\gamma_j \qquad (1\le j\le m),
\]
and together with the unchanged regions $C_\ell$ for $\ell\ne i$ these regions form a convex partition of $\R^2$.
\end{lemma}

\begin{proof}
Define a probability measure $\nu$ by
\[
\nu(A)=\frac{\mu(A\cap C_i)}{\mu(C_i)}.
\]
This is a nice probability measure.
Because $\mathcal F$ is fully disproportionate, there exists $(D_1,\dots,D_m)\in\mathcal F$ such that
\[
\nu(D_j)=\frac{\gamma_j}{\mu(C_i)}
\qquad (1\le j\le m).
\]
 Each set $C_i\cap D_j$ is closed and convex, their interiors are pairwise disjoint, and their union is $C_i$. Moreover,
\[
\mu(C_i\cap D_j)=\mu(C_i)\nu(D_j)=\gamma_j.
\]
Replacing $C_i$ by these regions gives the desired refinement.
\end{proof}

Repeated applications of Lemma~\ref{lem:refine} are conveniently encoded by a rooted tree.

\begin{proof}[Proof of Theorem~\ref{thm:nesting-intro}]
Let $r$ be the root of the tree $T$. For every vertex $u$, let $L(u)$ denote the set of leaves in the subtree rooted at $u$, and define
\[
a(u)=\sum_{\ell\in L(u)} \alpha_\ell,
\]
where $\alpha_\ell$ is the prescribed mass of the leaf $\ell$. We construct convex regions $C_u$ for all vertices of $T$.

Begin with $C_r=\R^2$, so that $\mu(C_r)=1=a(r)$. Suppose now that $u$ is an internal vertex, that $C_u$ has already been constructed, and that its children are $u_1,\dots,u_{d(u)}$. Then
\[
a(u_1)+\cdots+a(u_{d(u)})=a(u)=\mu(C_u).
\]
Apply Lemma~\ref{lem:refine} with the original measure $\mu$ to the current partition, its region $C_u$, the fully disproportionate family $\mathcal F_u$, and the target masses $a(u_1),\dots,a(u_{d(u)})$. This partitions $C_u$ into child regions $C_{u_1},\dots,C_{u_{d(u)}}$ with the correct masses. Iterating from the root to the leaves yields convex regions $C_\ell$ for all leaves $\ell\in L(r)$, and these form a convex partition of the plane with
$
\mu(C_\ell)=a(\ell)=\alpha_\ell.
$
\end{proof}

\section*{Acknowledgments}
The authors acknowledge the assistance of ChatGPT (OpenAI) in developing
the arguments in Sections~\ref{sec:diag} and~\ref{sec:cobweb}, and in
preparing and revising the writing of this paper.  The authors reviewed and edited the content and take full responsibility for the content of the publication.

\appendix
\section[Proof of Claim 2.1]{Proof of Claim~\ref{clm:wheel-boundary}}
\label{app:wheel-boundary-proof}

\begin{proof}
If $i=n+1$ and $x_{n+1}=\eps<1/3$, then $r(x)=\eps$, so all vertices $v_j(x)$ lie in a disk of radius $2\eps$ around $b_x$. Hence
\[
\area(R_{n+1}(x)\cap D)\leq4\pi\eps^2,
\]
and therefore $\mu(R_{n+1}(x))\to0$ uniformly by absolute continuity.

Now let $i\leq n$ and suppose $x_i=\eps$. Write $a=p_{i-1}(x)$ and $c=p_i(x)$. If $x_{n+1}\geq2/3$, then $D\subseteq R_{n+1}(x)$ and $\mu(R_i(x))=0$. Thus assume $x_{n+1}<2/3$. Then $S(x)>1/3$, so the circular arc from $a$ to $c$ has angular length
\[
\theta=2\pi\frac{x_i}{S(x)}\leq6\pi\eps.
\]
The region $R_i(x)$ is contained in the cone $b_x+\pos(a-b_x,c-b_x)$.
The intersection of this cone with $D$ is contained in the union of
$\conv\{b_x,a,c\}$ and the circular cap bounded by the chord $ac$ and the
counterclockwise arc from $a$ to $c$.
Here $a,c$ are the original circle points, not the dilated vertices
$v_{i-1}(x),v_i(x)$. If $r(x)<1$, the part of this triangle between
$[v_{i-1}(x),v_i(x)]$ and $[a,c]$ belongs to $R_i(x)\cap D$.
Thus the triangle term cannot in general be omitted. The triangle has
area at most $|a-c|\leq\theta$, and the cap has area at most
$2(1-\cos(\theta/2))\leq\theta^2/4$. Hence
\[
\area(R_i(x)\cap D)\leq\theta+\frac{\theta^2}{4}
\leq6\pi\eps+9\pi^2\eps^2\to0.
\]
Again absolute continuity implies $\mu(R_i(x))\to0$ uniformly. This proves the claim.
\end{proof}

\section[Proof of Lemma 3.1]{Proof of Lemma~\ref{lem:boundary}}
\label{app:boundary-proof}

\begin{proof}
Fix $\eta>0$. By absolute continuity of $\mu$, choose $\rho>0$ such
that
\[
\area(A)<\rho\implies\mu(A)<\eta
\]
for every measurable set $A\subseteq D$.

\medskip
\noindent\emph{Geometric cone estimate.}
Set
\[
\delta=\min\left\{\frac1{16},
                  \left(\frac{\rho}{32\pi}\right)^2\right\}.
\]
We first show that, uniformly over all admissible configurations,
\[
a_i<\delta\implies
\area\bigl(D\cap(b+\pos(q_{i-1}-b,q_i-b))\bigr)<\rho.
\]

It suffices to consider $i=1$. Indeed, the cyclic shift
$(p_0,p_1,p_2,p_3)\mapsto(p_2,p_3,p_0,p_1)$ and the reflected reversal
$(p_0,p_1,p_2,p_3)\mapsto(Jp_0,Jp_3,Jp_2,Jp_1)$, where
$J(x,y)=(x,-y)$ is reflection across the $x$-axis, preserve the
construction when the arc lengths are relabeled accordingly and
$\lambda,\kappa$ are interchanged. They preserve the roles of the
anchored vertices and induce the same relabeling or reflection of
the $q_j$ and their barycenter. Together they take any side to the
first side. Since reflection preserves $D$ and area, it also
preserves the corresponding cone-intersection area.

After a rotation, assume $p_0=(1,0)$ and suppose $0<a_1<\delta$.
We will show that
\[
\area\bigl(D\cap(b+\pos(p_0-b,q_1-b))\bigr)
\leq32\pi\sqrt{a_1}.
\]
Since a chord is no longer than its corresponding circular arc,
\[
|p_1-p_0|\leq a_1,\qquad |p_2-p_0|\leq a_1+a_2.
\]
The definitions of $z_1$ and $q_1$ give
\[
z_1-p_0=\frac{a_1}{a_1+a_2}(p_2-p_0),\qquad
q_1-p_0=\lambda(p_1-p_0)
       +(1-\lambda)\frac{a_1}{a_1+a_2}(p_2-p_0).
\]
Consequently,
\[
|z_1-p_0|\leq a_1,\qquad
|q_1-p_0|\leq\lambda|p_1-p_0|+(1-\lambda)|z_1-p_0|
\leq a_1.
\]
The segment $[q_1,q_3]$ crosses the relative interior of $[p_0,p_2]$,
so $q_0,q_1,q_2,q_3$ form a strictly convex quadrilateral.
Its barycenter $b$ is an interior point, and $[p_0,q_1]$ is one of
its sides.

We first establish two area estimates. Let $\vartheta\in(0,\pi)$
be the angle between $p_0-b$ and $q_1-b$. Then
\[
2\sin\frac{\vartheta}{2}
=\left|\frac{p_0-b}{|p_0-b|}-\frac{q_1-b}{|q_1-b|}\right|
\leq\frac{2|q_1-p_0|}{|p_0-b|}.
\]
For the equality, the normalized vectors have length one and angle
$\vartheta$, so expanding the squared norm gives
\[
\left|\frac{p_0-b}{|p_0-b|}-\frac{q_1-b}{|q_1-b|}\right|^2
=2-2\frac{\langle p_0-b,q_1-b\rangle}
{|p_0-b|\,|q_1-b|}
=2-2\cos\vartheta
=4\sin^2\frac{\vartheta}{2}.
\]
Taking the nonnegative square root proves the equality. For the
inequality, insert $(q_1-b)/|p_0-b|$ and use the triangle inequality:
\[
\begin{aligned}
\left|\frac{p_0-b}{|p_0-b|}-\frac{q_1-b}{|q_1-b|}\right|
&\leq\frac{|p_0-q_1|}{|p_0-b|}
+\frac{\bigl||q_1-b|-|p_0-b|\bigr|}{|p_0-b|}\\
&\leq\frac{2|q_1-p_0|}{|p_0-b|},
\end{aligned}
\]
where the last step is the reverse triangle inequality.
Since $\sin(\vartheta/2)\geq\vartheta/\pi$ and $D\subseteq B(b,2)$,
the area of the circular sector of radius $2$ gives
\begin{equation}\label{eq:cone-angle-bound}
\area\bigl(D\cap(b+\pos(p_0-b,q_1-b))\bigr)
\leq2\vartheta\leq\frac{2\pi|q_1-p_0|}{|p_0-b|}.
\end{equation}

For the second estimate, suppose $q_1-p_0=(-u,v)$, where
$u\geq0$ and $v>0$. The cone is contained in the union of the triangle
$\conv\{b,p_0,q_1\}$ and the exterior halfplane bounded by the
supporting line through $p_0,q_1$. The triangle has area at most
$|q_1-p_0|\leq a_1$. The exterior halfplane is given by
$v(x-1)+uy\geq0$, and its intersection with $D$ is a circular cap
of thickness $1-v/\sqrt{u^2+v^2}$. Every cross-section of $D$ has
length at most $2$, so
\begin{equation}\label{eq:cone-cap-bound}
\begin{aligned}
\area\bigl(D\cap(b+\pos(p_0-b,q_1-b))\bigr)
&\leq a_1+2\left(1-\frac{v}{\sqrt{u^2+v^2}}\right)\\
&\leq a_1+\left(\frac{u}{v}\right)^2.
\end{aligned}
\end{equation}
Here the last inequality follows from
$2(1-1/\sqrt{1+x})\leq x$ for $x\geq0$.

We distinguish three cases. Throughout, $a_1\leq1/16$, so
$a_1^{1/4}\leq1/2$.

\medskip
\noindent\emph{Case 1: $a_1+a_2\leq a_1^{1/4}$.}
Both $p_1-p_0$ and $p_2-p_0$ have positive second coordinates.
The ratios of their negative first coordinates to their second
coordinates are $\tan(a_1/2)$ and $\tan((a_1+a_2)/2)$,
respectively. Since $q_1-p_0$ is the nonnegative combination of
$p_1-p_0$ and $p_2-p_0$, it also has positive second
coordinate and satisfies
\[
\frac{u}{v}\leq\tan\frac{a_1+a_2}{2}
\leq\tan\frac{a_1^{1/4}}{2}\leq a_1^{1/4}.
\]
The last inequality uses $\tan x\leq2x$ for $0\leq x\leq1/4$.
By~\eqref{eq:cone-cap-bound},
\[
\area\bigl(D\cap(b+\pos(p_0-b,q_1-b))\bigr)
\leq a_1+\sqrt{a_1}\leq2\sqrt{a_1}.
\]

\medskip
\noindent\emph{Case 2: $a_1^{1/4}<a_1+a_2<2\pi-a_1^{1/4}$.}
Write $b=(b_1,b_2)$, and use $(q_j)_1,(q_j)_2$ for the coordinates
of $q_j$. All four $q_j$ lie in $D$, and
$p_2=q_2=(\cos(a_1+a_2),\sin(a_1+a_2))$. Therefore
\[
\begin{aligned}
|p_0-b|&\geq1-b_1
=\frac14\sum_{j=0}^3\bigl(1-(q_j)_1\bigr)
\geq\frac{1-\cos(a_1+a_2)}4\\
&\geq\frac{1-\cos(a_1^{1/4})}4
\geq\frac{\sqrt{a_1}}{16}.
\end{aligned}
\]
The last inequality uses $1-\cos x\geq x^2/4$ for $0\leq x\leq1/2$.
Combining~\eqref{eq:cone-angle-bound} with $|q_1-p_0|\leq a_1$ gives
\[
\area\bigl(D\cap(b+\pos(p_0-b,q_1-b))\bigr)
\leq\frac{32\pi a_1}{\sqrt{a_1}}=32\pi\sqrt{a_1}.
\]

\medskip
\noindent\emph{Case 3: $a_1+a_2\geq2\pi-a_1^{1/4}$.}
Since $a_1+a_2+a_3+a_4=2\pi$, we have
\[
0<a_3+a_4\leq a_1^{1/4}\leq\frac12,
\qquad a_1+a_2>4,
\]
and
\[
p_2=(\cos(a_3+a_4),-\sin(a_3+a_4)),\qquad (q_3)_2\leq0.
\]
The latter inequality holds because $p_3$ lies on the short arc
from $p_2$ to $p_0$ below the $x$-axis, while $z_3\in[p_2,p_0]$.

If $\lambda\leq a_3+a_4$, then $|p_2-p_0|\leq a_3+a_4$ and the
formula for $q_1-p_0$ gives
\[
|q_1-p_0|
\leq\lambda a_1+\frac{a_1(a_3+a_4)}{a_1+a_2}
\leq\frac54a_1(a_3+a_4).
\]
Moreover, $\sin(a_3+a_4)\geq(a_3+a_4)/2$ and
$(q_1)_2\leq\lambda a_1$, so
\[
\begin{aligned}
b_2&=\frac{(q_1)_2-\sin(a_3+a_4)+(q_3)_2}{4}\\
&\leq\frac{\lambda a_1-\sin(a_3+a_4)}4
\leq\frac{(a_3+a_4)(a_1-1/2)}4
\leq-\frac{a_3+a_4}{16}.
\end{aligned}
\]
Thus $|p_0-b|\geq(a_3+a_4)/16$. By~\eqref{eq:cone-angle-bound},
\[
\area\bigl(D\cap(b+\pos(p_0-b,q_1-b))\bigr)
\leq40\pi a_1\leq10\pi\sqrt{a_1},
\]
where the final inequality uses $a_1\leq1/16$.

If instead $\lambda>a_3+a_4$, write $q_1-p_0=(-u,v)$ as in the
second area estimate. Using $\sin a_1\geq a_1/2$,
$\sin(a_3+a_4)\leq a_3+a_4$, and $a_1+a_2>4$, we obtain
\[
\begin{aligned}
v&=\lambda\sin a_1
-(1-\lambda)\frac{a_1}{a_1+a_2}\sin(a_3+a_4)\\
&\geq\frac{\lambda a_1}{2}-\frac{a_1(a_3+a_4)}4
\geq\frac{\lambda a_1}{4}>0.
\end{aligned}
\]
Similarly, $1-\cos x\leq x^2/2$ gives
\[
0\leq u\leq\frac{\lambda a_1^2}{2}
+\frac{a_1(a_3+a_4)^2}{8}.
\]
Consequently,
\[
\frac{u}{v}
\leq2a_1+\frac{(a_3+a_4)^2}{2\lambda}
\leq2a_1+\frac{a_3+a_4}{2}
\leq a_1^{1/4},
\]
since $a_3+a_4\leq a_1^{1/4}$ and
$2a_1\leq a_1^{1/4}/2$ for $a_1\leq1/16$.
By~\eqref{eq:cone-cap-bound},
\[
\area\bigl(D\cap(b+\pos(p_0-b,q_1-b))\bigr)
\leq a_1+\sqrt{a_1}\leq2\sqrt{a_1}.
\]

In all three cases the area is at most $32\pi\sqrt{a_1}$.
Since $a_1<\delta\leq(\rho/(32\pi))^2$, it is strictly less than
$\rho$. All estimates are independent of $\lambda$, $\kappa$,
and the other arc lengths. The initial relabelings and reflections
show that the same $\delta$ works for every $i\in\{1,2,3,4\}$.

\medskip
\noindent\emph{Boundary estimates.}
Choose $\eps_0>0$ so small that, whenever $0<\eps<\eps_0$,
\[
\pi\sqrt{\eps}<\rho,\qquad
2\pi\sqrt{\eps}<\delta,\qquad
\pi(\eps+\sqrt{\eps})<\rho,\qquad
\frac{16\eps}{\sqrt{\eps}-\eps}<\rho.
\]
We may also require $\eps_0<1/16$.

Suppose first that $x_i=\eps$. Put $S=x_1+x_2+x_3+x_4=1-y_1-y_2$.
If $S\leq\sqrt{\eps}$, then
\[
\area(P(x)\cap D)=\pi(y_1+y_2)=\pi(1-S)
\geq\pi(1-\sqrt{\eps}).
\]
Since the regions partition $D$, it follows that
\[
\area(E_i(x)\cap D)\leq\pi\sqrt{\eps}<\rho.
\]
If instead $S>\sqrt{\eps}$, then
\[
a_i=\frac{2\pi\eps}{S}<2\pi\sqrt{\eps}<\delta.
\]
The region $E_i(x)$ is contained in the cone based at $b$ through
$q_{i-1}$ and $q_i$. The geometric cone estimate proved above
therefore gives
\[
\area(E_i(x)\cap D)<\rho.
\]

Now suppose that $y_1=\eps$. If $y_2\leq\sqrt{\eps}$, then
\[
\area(T_1(x)\cap D)
\leq\area(P(x)\cap D)
=\pi(y_1+y_2)
\leq\pi(\eps+\sqrt{\eps})<\rho.
\]
Assume therefore that $y_2>\sqrt{\eps}$. Measure signed heights
from the line $p_0p_2$, with the positive direction pointing toward
$q_1$. The heights of $q_0,q_1,q_2,q_3$ are $0,h_1,0,-h_3$,
respectively, so the height of their barycenter $b$ is
$(h_1-h_3)/4$. Since
\[
\frac{h_1}{h_3}=\frac{y_1}{y_2}
=\frac{\eps}{y_2}<\sqrt{\eps}<1,
\]
we have $h_1<h_3$. Every point of $\conv\{q_0,q_1,q_2\}$ has
nonnegative height, so its displacement from $b$ in the positive
normal direction is at least $(h_3-h_1)/4$. The dilation centered
at $b$ multiplies this displacement by $r$. If $T_1(x)\cap D$ is
empty, its area is zero. Otherwise, choose $z\in T_1(x)\cap D$.
Then
\[
\frac{r(h_3-h_1)}4\leq|z-b|\leq2,
\]
where the last inequality holds because both $z$ and $b$ belong
to the unit disk. Rearranging and multiplying by $h_1$ gives
\[
rh_1\leq\frac{8h_1}{h_3-h_1}.
\]
The intersection of $T_1(x)$ with $D$ lies in a strip of width
$rh_1$, and a strip of width $w$ meets the unit disk in area at
most $2w$. Hence
\[
\area(T_1(x)\cap D) \leq 2rh_1 
\leq\frac{16h_1}{h_3-h_1}
=\frac{16y_1}{y_2-y_1}
\leq\frac{16\eps}{\sqrt{\eps}-\eps}<\rho.
\]
The case $y_2=\eps$ is symmetric. Thus every region on its
corresponding coordinate face has intersection with $D$ of area
less than $\rho$. By the choice of $\rho$, its $\mu$-measure is
less than $\eta$. This proves the lemma.
\end{proof}

\end{document}